\newif\ifSNtemplate
\IfFileExists{sn-jnl.cls}{\SNtemplatetrue}{\SNtemplatefalse}
\ifSNtemplate
  \documentclass[pdflatex,sn-mathphys-num]{sn-jnl}
\else
  \documentclass[11pt,a4paper]{article}
  \usepackage[left=30mm,right=30mm,top=28mm,bottom=29mm]{geometry}
  \usepackage[numbers,sort&compress]{natbib}
  \usepackage{hyperref}
  \providecommand{\backmatter}{}
\fi

\usepackage{amsmath,amssymb,amsthm,mathtools}
\usepackage{xcolor}
\usepackage{xurl}
\ifSNtemplate\theoremstyle{thmstyleone}\else\theoremstyle{plain}\fi
\newtheorem{theorem}{Theorem}[section]
\newtheorem{lemma}[theorem]{Lemma}
\newtheorem{proposition}[theorem]{Proposition}
\newtheorem{corollary}[theorem]{Corollary}
\ifSNtemplate\theoremstyle{thmstylethree}\else\theoremstyle{definition}\fi
\newtheorem{definition}[theorem]{Definition}
\ifSNtemplate\theoremstyle{thmstyletwo}\else\theoremstyle{remark}\fi
\newtheorem{remark}[theorem]{Remark}
\newcommand{\JJ}{\widehat{\J}}
\newcommand{\Fock}{\mathcal F}
\newcommand{\cardc}{\mathfrak c}
\newcommand{\HH}{\mathrm{HH}}
\DeclareMathOperator{\im}{im}

\newcommand{\C}{\mathbb C}
\newcommand{\Z}{\mathbb Z}
\newcommand{\J}{\mathcal J}
\newcommand{\Dcal}{\mathcal D}
\DeclareMathOperator{\tr}{tr}
\numberwithin{equation}{section}
\ifSNtemplate\else
  \AtBeginDocument{%
    \setlength{\abovedisplayskip}{9pt plus 2pt minus 3pt}%
    \setlength{\belowdisplayskip}{9pt plus 2pt minus 3pt}%
  }
\fi
\hypersetup{
  pdftitle={Central extensions and positive-energy representations of the Lie algebra of generalized Jacobi matrices},
  pdfauthor={Haibo Chen, Yang Chen, Xiaoling Liao, Yucai Su},
  pdfsubject={Lie algebra cohomology and positive-energy representations},
  pdfkeywords={Generalized Jacobi matrices, central extensions, Lie algebra cohomology,
    Kahler differentials, positive-energy representations},
  colorlinks=true,linkcolor=black,citecolor=black,urlcolor=black,
  bookmarksnumbered=true,bookmarksdepth=2
}

\begin{document}
\raggedbottom

\ifSNtemplate
\title[Central extensions of generalized Jacobi matrices]{Central extensions and positive-energy representations of the Lie algebra of generalized Jacobi matrices}
\author[1]{\fnm{Haibo} \sur{Chen}}\email{hypo1025@jmu.edu.cn}
\author[1]{\fnm{Yang} \sur{Chen}}\email{chenyang1729@hotmail.com}
\author[1]{\fnm{Xiaoling} \sur{Liao}}\email{liaoxl@jmu.edu.cn}
\author*[1]{\fnm{Yucai} \sur{Su}}\email{yucaisu@jmu.edu.cn}
\affil[1]{\orgdiv{School of Science}, \orgname{Jimei University},
  \orgaddress{\city{Xiamen}, \state{Fujian} \postcode{361021}, \country{China}}}
\else
\title{Central extensions and positive-energy representations of the Lie algebra of generalized Jacobi matrices}
\author{Haibo Chen, Yang Chen, Xiaoling Liao and Yucai Su\\[5pt]
  \small School of Science, Jimei University, Xiamen, Fujian 361021, China\\[3pt]
  \small Corresponding author\quad Yucai Su, \href{mailto:yucaisu@jmu.edu.cn}{yucaisu@jmu.edu.cn}\\
  \small \texttt{hypo1025@jmu.edu.cn}, \texttt{chenyang1729@hotmail.com}, \texttt{liaoxl@jmu.edu.cn}}
\date{}
\fi
\newcommand{\articleabstract}{%
Normal ordering on fermionic Fock space gives a one-dimensional central
extension of the Lie algebra $\J$ of complex bi-infinite matrices with
finitely many nonzero diagonals. We determine the universal central
extension for ordinary algebraic cochains. Its kernel is $\C\oplus Q$,
where $Q$ is the space of shift coinvariants of the K\"ahler differentials
of $\C^\Z$ over $\C$. We prove that $\dim_\C Q=2^{\aleph_0}$ and
$H^2_{\mathrm{alg}}(\J,\C)\cong\C\oplus Q^*$, with $Q^*$ the algebraic
dual. Commuting diagonal matrices detect the additional classes.
The differential cocycles pull back to zero under the standard
embeddings of differential operators on the circle. The second homology
of each classical Jacobi subalgebra of type $B$, $C$ or $D$ considered
here also has dimension $2^{\aleph_0}$.
For cochains jointly continuous on each subspace of fixed bandwidth,
the cutoff class spans the second cohomology. Every positive-energy
module with finite-dimensional energy spaces factors through the cutoff
extension, without any continuity assumption. The copy of $Q$ in the universal extension is the
intersection of the kernels of all irreducible modules of this kind. Any two
fermionic Fock sectors of distinct charges suffice to compute this
intersection. If infinite-dimensional energy spaces are allowed, every character
of the extension kernel occurs on an irreducible positive-energy module.}
\newcommand{\articlekeywords}{Generalized Jacobi matrices, central extensions,
  Lie algebra cohomology, K\"ahler differentials, positive-energy representations}
\newcommand{\articlemsc}{17B56, 17B65, 16E40, 13N05}

\ifSNtemplate
\abstract{\articleabstract}
\keywords{\articlekeywords}
\pacs[Mathematics Subject Classification (2020)]{\articlemsc}
\maketitle
\else
\maketitle
\begin{abstract}
\articleabstract
\par\medskip\noindent\textbf{Keywords}\quad\articlekeywords.
\par\smallskip\noindent\textbf{Mathematics Subject Classification (2020)}\quad\articlemsc.
\end{abstract}
\fi

\section{Introduction and main results}
Let $\J$ be the Lie algebra of complex matrices $X=(x_{ij})_{i,j\in\Z}$
with $x_{ij}=0$ for $|i-j|>N$, where the bandwidth bound $N$ may
depend on $X$. Its bracket is the matrix commutator. Each diagonal
is an arbitrary two-sided sequence. Define $u,P\in\J$ such that on the coordinate vectors $e_j$
put $ue_j=e_{j-1}$ and $Pe_j=1_{\{j\ge0\}}e_j$. Only finitely many
nonzero entries of $X$ cross the cut between $-1$ and $0$. Consequently
$[P,X]$ has finite support, and the cutoff cocycle
\[
 \omega(X,Y)=\tr([P,X]Y)
\]
is defined by a finite sum. In the extension $\J\oplus\C C$ with
bracket $[X,Y]_{\mathrm{cut}}=[X,Y]+\omega(X,Y)C$, the commuting
powers of $u$ have lifts satisfying the Heisenberg relations
$[u^m,u^n]_{\mathrm{cut}}=-m\delta_{m+n,0}C$.

On fermionic Fock space, normal ordering adds a scalar term to the
commutator of two bilinears. With the negative sites occupied in the
vacuum, this term is $-\omega(X,Y)$. This central extension occurs
in the multicomponent Kadomtsev--Petviashvili (KP) hierarchy of Kac
and van de Leur~\cite{KvdL03,KvdL23} and in the symmetries of the KP
hierarchy~\cite[Section~1]{Alexandrov}. Kac and Radul~\cite{KR}
used central extensions of banded matrix algebras to construct
quasifinite highest weight modules for
$W_{1+\infty}$, the universal central extension of the Lie algebra of
differential operators on the circle (see also~\cite{S}). At positive integral central
charge $N$, Frenkel, Kac, Radul and Wang~\cite{FKRW} identified the
associated simple vertex algebra with $\mathcal W_1(\mathfrak{gl}_N)$.
At charge $-N$, Kac and Radul~\cite{KR96} used the commuting actions of
$\mathfrak{gl}_N$ and a centrally extended matrix algebra on the Fock
space of $N$ pairs of charged bosons.

In the 1980s, V.~G. Kac asked the last author whether every scalar two-cocycle on
$\J$ is cohomologous to a multiple of $\omega$. The cohomology ring in
Feigin and Tsygan~\cite[Theorem~1(a)]{FT} has one generator in degree
two. For complex matrices, Fialowski and Iohara
\cite[Corollary~7.12 and Theorem~7.14]{FI} describe the corresponding
one-dimensional extension as universal.

For the ordinary algebraic Chevalley--Eilenberg complex
\[
 C^q_{\mathrm{alg}}(\J,\C)
 =\operatorname{Hom}_{\C}\bigl(\textstyle\bigwedge^q_{\C}\J,\C\bigr)
\]
the answer to Kac's question is negative. The matrix units span only
the ideal of matrices of finite support. We construct cocycles that
vanish whenever either argument lies in this ideal but are nonzero on
pairs of diagonal matrices. Such pairs detect cohomology classes since
all coboundaries vanish on commuting pairs. The cutoff class alone
survives under the continuity condition of
Theorem~\ref{thm:continuous-main}. A related phenomenon occurs in
representation theory. Two irreducible Fock modules already determine
the quotient through which every quasifinite positive-energy
representation factors.

Identify the diagonal subalgebra $A$ with $\C^\Z$, with pointwise
multiplication. Conjugation by $u$ acts on $A$ by
$(\sigma f)(j)=f(j+1)$. We call $m$ the principal degree of $Au^m$.

\begin{definition}
The $A$-module $\Omega^1_{A/\C}$ of K\"ahler differentials is generated
by the symbols $df$ for $f\in A$, subject to the relations
\[
 d(f+g)=df+dg,\qquad d(fg)=f\,dg+g\,df,\qquad
 dc=0\quad(c\in\C).
\]
The derivation $d\colon A\to\Omega^1_{A/\C}$ is universal. For every
$A$-module $M$, composition with $d$ induces an isomorphism
$\operatorname{Hom}_A(\Omega^1_{A/\C},M)\cong\operatorname{Der}_{\C}(A,M)$.
\end{definition}

The action $\sigma(f\,dg)=(\sigma f)\,d(\sigma g)$ defines a shift
on $\Omega^1_{A/\C}$. Write
\[
 Q=\Omega^1_{A/\C}/(\sigma-1)\Omega^1_{A/\C},\qquad
 Q^*=\operatorname{Hom}_{\C}(Q,\C).
\]
We take coinvariants in complex vector spaces and denote the image
of a form $\eta$ by $[\eta]$. For homogeneous matrices set
\[
 \Xi(fu^m,gu^n)=\delta_{m+n,0}[f\,d(\sigma^m g)],\qquad
 \chi_\ell=\ell\circ\Xi\quad(\ell\in Q^*).
\]

\begin{theorem}\label{thm:main}
Every algebraic two-cocycle on $\J$ has a unique expression
\[
 c=\lambda\omega+\chi_\ell+\delta\varphi,\qquad
 \lambda\in\C,\quad\ell\in Q^*,\quad\varphi\in\J^*,
\]
where $\delta\varphi(X,Y)=\varphi([X,Y])$. Its class is determined by
\[
 \lambda=-c(u,u^{-1}),\qquad \ell([f\,dg])=c(f,g)\quad(f,g\in A).
\]
The pair $(\omega,\Xi)$ defines the universal central extension, and
\[
 H^2_{\mathrm{alg}}(\J,\C)\cong\C\oplus Q^*,\qquad
 H_2(\J,\C)\cong\C\oplus Q,\qquad \dim_\C Q=2^{\aleph_0}.
\]
Each $\chi_\ell$ is supported in total degree zero, vanishes if either
argument has finite support, and pulls back to zero under every
embedding $\iota_\alpha$ of the differential operators on the circle
defined in Section~\ref{sec:polynomial}.
\end{theorem}

To determine $\dim_\C Q$, we construct a field quotient of $A$ in which
the translates of two sequences are algebraically independent. Exterior
powers of their differentials detect nonzero classes in $Q$
(Section~\ref{sec:construction}). For the classification, we split the
index set into even and odd integers. The cocycle identity relates the
two diagonal blocks and implies shift invariance on $A$. Applying it
to degrees $(0,m,-m)$ gives the Leibniz rule. Once we have subtracted
the differential cocycle and normalized the pairing of degrees
$1$ and $-1$, the identity on $(fu^{k-1},u,u^{-k})$ determines every
remaining pairing (Section~\ref{sec:exhaustion}).

Write $\cardc=2^{\aleph_0}$. The reflection $\rho_0$ defined by
$(\rho_0f)(j)=f(-j)$ conjugates $\sigma$ to $\sigma^{-1}$ and hence
induces an involution $\rho$ on $Q$. Put $Q^\rho=\ker(\rho-1)$.

\begin{theorem}\label{thm:classical-main}
For each inclusion $j:\mathfrak g\hookrightarrow\J$ with
$\mathfrak g=\mathfrak b_J$, $\mathfrak c_J$ or $\mathfrak d_J$ as in
Section~\ref{sec:classical-jacobi}, the induced map on second homology
has image $\C\oplus Q^\rho$ under the identification of
Theorem~\ref{thm:main}. Moreover,
\[
 \dim_\C H_2(\mathfrak g,\C)=\cardc,\qquad
 \dim_\C H^2_{\mathrm{alg}}(\mathfrak g,\C)=
 \dim_\C\im j^*=2^{\cardc},
\]
where $j^*$ denotes restriction in degree two. The restricted cutoff
extension is nontrivial and fails to be universal.
\end{theorem}

\begin{theorem}\label{thm:continuous-main}
Suppose cochains are jointly continuous on each fixed-bandwidth subspace,
with the product topology on each diagonal. Inclusion into algebraic
cochains induces an isomorphism onto the cutoff line,
\[
 H^2_{\mathrm{bw}}(\J,\C)\ \xrightarrow{\;\sim\;}
 \C\cdot[\omega]\ \subset H^2_{\mathrm{alg}}(\J,\C).
\]
This holds for both the usual and the discrete topology on $\C$.
\end{theorem}

Write $\JJ=\J\oplus\C C\oplus Z(Q)$ for the universal extension,
where $C$ corresponds to $1\in\C$ in the kernel and $Z(q)$ denotes
the central element associated with $q\in Q$. The lifts
$\widehat X=(X,0,0)$ have the same principal degrees as $X$, and the
kernel has degree zero. A positive-energy module has a grading
$V=\bigoplus_{n\ge0}V_n$ on which degree $m$ lowers energy by $m$.
It is quasifinite if each $V_n$ is finite-dimensional.

\begin{theorem}\label{thm:energy-main}
Every quasifinite positive-energy $\JJ$-module factors through
$\JJ/Z(Q)$. Let $\mathcal P$ denote the class of irreducible quasifinite positive-energy modules
and let $\rho_V$ denote the action on $V$. The charge-zero and charge-one
fermionic Fock modules $\Fock^{(0)},\Fock^{(1)}$ belong to $\mathcal P$ and
\[
 \bigcap_{V\in\mathcal P}\ker\rho_V
 =\ker\rho_{\Fock^{(0)}}\cap\ker\rho_{\Fock^{(1)}}=Z(Q).
\]
For any $c\in\C$ and $\ell\in Q^*$ there is an irreducible positive-energy
module on which $C$ acts by $c$ and $Z(q)$ by $\ell(q)$. If $\ell\ne0$,
every nonzero energy space of such a module is infinite-dimensional.
\end{theorem}

The factorization follows from a property of the bilateral shift.
On a finite-dimensional energy space the commutators of lifted diagonal
matrices define a shift-invariant bilinear map whose left radical has
finite codimension. Lemma~\ref{lem:energy-rank} forces this map to
vanish, even when the central action is not semisimple.
Section~\ref{sec:applications} proves
Theorems~\ref{thm:classical-main}--\ref{thm:energy-main}.

Finally, let $B$ be the associative algebra of banded matrices. In
Section~\ref{sec:comparison} we compute its first Hochschild homology
$\HH_1(B)\cong\C\oplus Q$. We identify the term $Q$ in the spectral
sequence of~\cite[Theorem~4.1]{FI} and explain why it disappears in
the inverse limit of the coefficient complexes in~\cite[Section~5.2]{FI}.
We compare the results with~\cite{FT,FI,FIclassical,Braunling} and show
that the inclusion into the Tate endomorphism algebra induces the
projection onto the cutoff summand in second Lie algebra homology
(Proposition~\ref{prop:comparison-tate}).

\section{Differential cocycles on generalized Jacobi matrices}\label{sec:construction}

\subsection{Shift coinvariants and algebraically independent translates}
The matrix $fu^m$ has entry $f(i)$ in position $(i,i+m)$ and zero
elsewhere. Reading off successive diagonals gives the unique expansion
\[
 X=\sum_{m=-N}^N f_m u^m,\qquad f_m(i)=x_{i,i+m},
\]
for a matrix of bandwidth at most $N$. Thus the associative algebra of
banded matrices is the skew Laurent algebra $B=A[u,u^{-1};\sigma]$,
with $uf=(\sigma f)u$, and $\J=B^-$ is its commutator Lie algebra. In
particular,
\[
 \begin{aligned}
 (fu^m)(gu^n)&=f\sigma^m(g)u^{m+n},\\
 [fu^m,gu^n]&=\bigl(f\sigma^m(g)-g\sigma^n(f)\bigr)u^{m+n}.
 \end{aligned}
\]
Write $\Omega^q_A=\bigwedge_A^q\Omega^1_{A/\C}$ and let $d$ denote
the exterior derivative. The shift on one-forms extends to
$\Omega_A^\bullet$ and commutes with $d$.

\begin{lemma}\label{lem:sequence-differences}
The map $\sigma-1:A\to A$ is surjective, and every exact one-form
has zero image in $Q$.
\end{lemma}

\begin{proof}
Given $f\in A$, set $g(0)=0$ and solve $g(j+1)-g(j)=f(j)$
recursively in both directions. Then $f=(\sigma-1)g$, whence
$df=d((\sigma-1)g)=(\sigma-1)dg$.
\end{proof}

To find one-forms with nonzero image in $Q$, we shall need a field
quotient of $A$ in which all translates of two sequences are
algebraically independent. The reflection conditions below allow us
to use the same construction for the orthogonal and symplectic
subalgebras in Section~\ref{sec:classical-jacobi}.

\begin{lemma}\label{lem:generic-sequence-field}
For every $l\in\Z$ there are rational-valued sequences $a,b\in A$ and
a field quotient $q:A\to K$ such that
\[
 a(l-j)=-a(j),\qquad b(l-j)=-b(j)\qquad(j\in\Z),
\]
and all the elements $q(\sigma^i a),q(\sigma^i b)$, $i\in\Z$, are
algebraically independent over $\C$.
\end{lemma}

\begin{proof}
Enumerate the finite nonempty words over $\mathbb Q^2$ as
$W_1,W_2,\ldots$. On the half-line $j>l/2$ assign to $(a(j),b(j))$
the successive letters of the concatenation
\[
 W_1\,\bigl(W_1 W_2\bigr)\,\bigl(W_1 W_2 W_3\bigr)\cdots.
\]
Extend the sequences by the stated reflection rules, setting
$a(l/2)=b(l/2)=0$ when $l$ is even. Every finite word occurs
arbitrarily far to the right.

For a nonzero polynomial $F\in\C[X_i,Y_i:i\in\Z]$ let $I$ be a finite
nonempty set of indices containing all those occurring in $F$. Put
\[
 S_F=\bigl\{j\in\Z:
     F\bigl((a(j+i),b(j+i))_{i\in I}\bigr)\ne0\bigr\}.
\]
The set $\mathbb Q^{2|I|}$ is Zariski dense in $\C^{2|I|}$, so we
may choose rational pairs $(r_i,s_i)$, $i\in I$, on which $F$ does
not vanish. Fill in the missing positions between $\min I$ and
$\max I$ with arbitrary rational pairs. Each occurrence of the
resulting word beginning at $j+\min I$ gives $j\in S_F$. Thus $S_F$
is infinite.

All polynomials here belong to the same polynomial ring, so for any
finite collection $F_1,\ldots,F_r$ of nonzero polynomials we have
\[
 S_{F_1}\cap\cdots\cap S_{F_r}=S_{F_1\cdots F_r}.
\]
The product is nonzero, and this intersection is infinite. The sets
$S_F$ together with the cofinite subsets of $\Z$ therefore have the
finite intersection property. Choose an ultrafilter $\mathcal U$
containing them and set
\[
 I_{\mathcal U}=\{f\in A:\{j:f(j)=0\}\in\mathcal U\},
 \qquad K=A/I_{\mathcal U}.
\]
The filter axioms make $I_{\mathcal U}$ a proper ideal. If
$f\notin I_{\mathcal U}$, the set where $f$ is nonzero belongs to
$\mathcal U$. Taking $g(j)=1/f(j)$ there and $g(j)=0$ elsewhere gives
$fg-1\in I_{\mathcal U}$. Hence $K$ is a field and the quotient map
$q:A\to K$ embeds the constant sequences in $K$.

For every $F$ as above the sequence
$F((\sigma^ia,\sigma^ib)_{i\in I})$ is nonzero on $S_F\in\mathcal U$.
Thus
\[
 F\bigl((q(\sigma^i a),q(\sigma^i b))_{i\in I}\bigr)\ne0
 \quad\text{in }K,
\]
which proves algebraic independence.
\end{proof}

\subsection{Exterior powers and the dimension of the coinvariant space}
If a one-form is a shift difference, the sum of any number of consecutive
translates telescopes. After exterior differentiation this gives a uniform
bound on the number of decomposable two-forms needed to express the sum.
Algebraically independent translates violate this bound.

\begin{lemma}\label{lem:exterior-rank-obstruction}
Let $a,b\in A$ and let $q:A\to K$ be a field quotient. Suppose that
for each $N\ge1$ the elements $q(\sigma^i a),q(\sigma^i b)$,
$0\le i<N$, are algebraically independent over $\C$. Then $[a\,db]\ne0$
in $Q$.
\end{lemma}

\begin{proof}
Suppose $[a\,db]=0$. Write
\[
 a\,db=(\sigma-1)\eta,\qquad
 \eta=\sum_{j=1}^{r}f_j\,dg_j,\qquad f_j,g_j\in A.
\]
Here $r$ is independent of $N$. Summing the first $N$ translates gives
\[
 \begin{aligned}
 \sum_{i=0}^{N-1}(\sigma^i a)\,d(\sigma^i b)
 &=\sigma^N\eta-\eta
 =\sum_{j=1}^r\bigl((\sigma^Nf_j)\,d(\sigma^Ng_j)-f_j\,dg_j\bigr).
 \end{aligned}
\]
Applying $d$ and using $d(f\,dg)=df\wedge dg$ yields
\[
 \sum_{i=0}^{N-1}d(\sigma^i a)\wedge d(\sigma^i b)
 =\sum_{j=1}^r
 \bigl(d(\sigma^N f_j)\wedge d(\sigma^N g_j)-df_j\wedge dg_j\bigr).
\]
The quotient map induces a morphism of differential algebras
$\Omega_A^\bullet\to\Omega_{K/\C}^\bullet$ sending $f\,dg$ to
$q(f)\,d(q(g))$. Put
\[
 x_i=q(\sigma^i a),\quad y_i=q(\sigma^i b),\qquad
 F_{ij}=q(\sigma^i f_j),\quad G_{ij}=q(\sigma^i g_j).
\]
Applying this morphism gives the identity in $\Omega^2_{K/\C}$
\begin{equation}\label{eq:rank-identity}
 \underbrace{\sum_{i=0}^{N-1}dx_i\wedge dy_i}_{\Lambda_N}
 =
 \underbrace{\sum_{j=1}^r
    \bigl(dF_{Nj}\wedge dG_{Nj}-dF_{0j}\wedge dG_{0j}\bigr)}_{\Theta_N}.
\end{equation}
All shifts are taken before applying $q$. No action of $\sigma$ on $K$
is needed.

Take $N=2r+1$. Each of the $2r$ terms in
$\Theta_N$ is a decomposable two-form, up to sign. Such a form has
square zero, and two-forms commute under exterior multiplication.
Writing $\Theta_N=\sum_{j=1}^{2r}\theta_j$, we obtain
\[
 \Theta_N^{\wedge N}
 =N!\!\sum_{1\le j_1<\cdots<j_N\le 2r}
 \theta_{j_1}\wedge\cdots\wedge\theta_{j_N}=0
\]
because the index set is empty.

On the other hand, $x_0,y_0,\ldots,x_{N-1},y_{N-1}$ extend to a
transcendence basis of $K/\C$. The differentials of this basis form
a $K$-basis of $\Omega^1_{K/\C}$. Indeed, the partial derivations
on the rational function field in this basis extend uniquely to
$K$ by separability. Evaluating on these derivations gives the linear
independence of the differentials. Consequently
\[
 \Lambda_N^{\wedge N}
 =N!\,dx_0\wedge dy_0\wedge\cdots\wedge dx_{N-1}\wedge dy_{N-1}
 \ne0.
\]
This contradicts \eqref{eq:rank-identity}.
\end{proof}

\begin{proposition}\label{prop:infinitely-many-differential-classes}
For the pair $a,b$ of Lemma~\ref{lem:generic-sequence-field},
\[
 [a\,d(P(\sigma)b)]\ne0\qquad
 \bigl(0\ne P\in\C[z,z^{-1}]\bigr).
\]
In particular, the classes $q_s=[a\,d(\sigma^s b)]$, $s\ge0$, are
linearly independent. The classes $[a\,d((b-\lambda)^{-1})]$,
$\lambda\in\C\setminus\mathbb Q$, also form a linearly independent
family, and $\dim_{\C}Q=2^{\aleph_0}$.
\end{proposition}

\begin{proof}
Use the quotient $q$ of Lemma~\ref{lem:generic-sequence-field} and
write $x_i=q(\sigma^i a)$, $y_i=q(\sigma^i b)$ for $i\in\Z$.
For $P(z)=\sum_{s=L}^R c_s z^s$ with $c_Lc_R\ne0$, set
\[
 z_i=q(\sigma^i P(\sigma)b)
     =\sum_{s=L}^R c_s y_{i+s},\qquad 0\le i<N.
\]
These are linear forms in $y_L,\ldots,y_{R+N-1}$. In the coefficient
matrix, the minor on the columns $y_R,\ldots,y_{R+N-1}$ is
\[
 \det(c_{R+j-i})_{0\le i,j<N}=c_R^N\ne0,
\]
where $c_s=0$ outside $[L,R]$. Indeed, entries with $j>i$ vanish.
Hence $z_0,\ldots,z_{N-1}$ extend to a linear coordinate system in
the $y$-variables. This change of coordinates preserves algebraic
independence over $\C(x_0,\ldots,x_{N-1})$. By
Lemma~\ref{lem:exterior-rank-obstruction} applied to $a,P(\sigma)b$,
we get $[a\,d(P(\sigma)b)]\ne0$. In particular,
\[
 \sum_{s=0}^n c_s q_s
 =\Bigl[a\,d\Bigl(\sum_{s=0}^n c_s\sigma^s b\Bigr)\Bigr]
\]
can vanish only when every $c_s$ is zero.

To obtain a family of cardinality $2^{\aleph_0}$ we vary the poles
of a rational function. As $b$ takes values in $\mathbb Q$, the
element $b-\lambda$ is invertible in $A$ for
$\lambda\in\C\setminus\mathbb Q$. Take distinct such
$\lambda_1,\ldots,\lambda_m$ and $d_1,\ldots,d_m\in\C$, not all zero.
Then
\[
 R(T)=\sum_{j=1}^m\frac{d_j}{T-\lambda_j},\qquad
 \sum_{j=1}^m d_j[a\,d((b-\lambda_j)^{-1})]=[a\,d(R(b))].
\]
At each $\lambda_j$ with $d_j\ne0$, the function $R$ has a simple pole
of residue $d_j$, so $R$ is nonconstant. Moreover,
$q(\sigma^i R(b))=R(y_i)$.

Write $R=U/V$ with $U,V\in\C[T]$. Each $y_i$ is a root of
\[
 U(T)-R(y_i)V(T)\in\C(R(y_i))[T],
\]
a nonzero polynomial since $U$ and $V$ are not proportional.
It follows that the extension
\[
 \C(x_i,R(y_i):0\le i<N)\ \subseteq\
 \C(x_i,y_i:0\le i<N)
\]
is algebraic. Both fields have transcendence degree $2N$, so the
$2N$ displayed generators of the smaller field are algebraically
independent. Lemma~\ref{lem:exterior-rank-obstruction} now gives
$[a\,d(R(b))]\ne0$, proving independence of the second family.

Finally, the classes $[f\,dg]$ with $f,g\in A$ span $Q$ over $\C$.
The two bounds coincide since
\[
 2^{\aleph_0}=|\C\setminus\mathbb Q|
 \le\dim_\C Q\le |A\times A|
 =(2^{\aleph_0})^{\aleph_0}=2^{\aleph_0}\vspace*{-20pt}.
\]
\end{proof}

\subsection{From diagonal forms to cocycles on banded matrices}
For $\ell\in Q^*$ the form $(f,g)\mapsto\ell([f\,dg])$ on $A$
extends to a cocycle on $\J$ by pairing opposite principal degrees.
The shift in the second argument comes from the product
$(fu^m)(gu^{-m})=f\sigma^m(g)$.

\begin{proposition}\label{prop:cyclic-cocycle-extension}
For each $\ell\in Q^*$ there is a Lie two-cocycle on $\J$ given on
homogeneous pairs by
\begin{equation}\label{eq:wild-cocycle}
 \chi_\ell(fu^m,gu^n)=
 \begin{cases}
  \ell([f\,d(\sigma^m g)]), & m+n=0,\\
  0, & m+n\ne0.
 \end{cases}
\end{equation}
\end{proposition}

\begin{proof}
Put $\varphi_\ell(a,b)=\ell([a\,db])$ for $a,b\in A$.
Lemma~\ref{lem:sequence-differences} gives
$[a\,db]+[b\,da]=[d(ab)]=0$, and the definition of $Q$ gives
$[\sigma^r\eta]=[\eta]$ for every one-form $\eta$ and $r\in\Z$.
Together with $a\,d(bc)=ab\,dc+ca\,db$ these identities yield
\begin{equation}\label{eq:phi-identities}
 \begin{gathered}
 \varphi_\ell(a,b)=-\varphi_\ell(b,a),\ \ \ \ \qquad
 \varphi_\ell(\sigma^r a,\sigma^r b)=\varphi_\ell(a,b),\\
 \varphi_\ell(ab,c)-\varphi_\ell(a,bc)+\varphi_\ell(ca,b)=0.\ \ \ \ \ \ \ \ \ \ \ \ \ \ \ \ \ \ \ \
 \end{gathered}
\end{equation}
On the associative algebra $B$ define $\Phi_\ell$ by
$\Phi_\ell(fu^m,gu^n)=\delta_{m+n,0}\varphi_\ell(f,\sigma^m g)$
and extend by bilinearity. For opposite degrees,
\[
 \Phi_\ell(fu^m,gu^{-m})
 =-\varphi_\ell(\sigma^m g,f)
 =-\varphi_\ell(g,\sigma^{-m}f)
 =-\Phi_\ell(gu^{-m},fu^m).
\]
All other homogeneous pairs give zero in both orders.

For a bilinear form $\Phi$ on $B$ set
\[
 H_\Phi(x,y,z)=\Phi(xy,z)-\Phi(x,yz)+\Phi(zx,y).
\]
Let $x=fu^m$, $y=gu^n$ and $z=hu^p$. Each term of
$H_{\Phi_\ell}(x,y,z)$ vanishes if $m+n+p\ne0$. Otherwise put
$a=f$, $b=\sigma^m g$ and $c=\sigma^{m+n}h$. The multiplication rule
and $p=-(m+n)$ give
\[
 \begin{aligned}
 \Phi_\ell(xy,z)&=\varphi_\ell(f\sigma^m g,\sigma^{m+n}h)
                  =\varphi_\ell(ab,c),\\
 \Phi_\ell(x,yz)&=\varphi_\ell(f,\sigma^m g\,\sigma^{m+n}h)
                  =\varphi_\ell(a,bc),\\
 \Phi_\ell(zx,y)&=\varphi_\ell(h\sigma^p f,\sigma^{p+m}g)
                  =\varphi_\ell(ca,b).
 \end{aligned}
\]
In the last equality we shifted both arguments by $\sigma^{-p}$.
Thus $H_{\Phi_\ell}=0$ by \eqref{eq:phi-identities}, so $\Phi_\ell$
is a cyclic Hochschild $1$-cocycle.

For any skew-symmetric $\Phi$, expansion of the commutators gives
\[
 \Phi([x,y],z)+\Phi([y,z],x)+\Phi([z,x],y)
 =H_\Phi(x,y,z)-H_\Phi(y,x,z).
\]
Taking $\Phi=\Phi_\ell$ proves the Lie cocycle identity for
$\chi_\ell$ on $\J=B^-$.
\end{proof}

\begin{lemma}\label{lem:cutoff}
The cutoff form $\omega(X,Y)=\tr([P,X]Y)$ is a Lie two-cocycle and
$\omega(u,u^{-1})=-1$. In particular its cohomology class is nonzero.
\end{lemma}

\begin{proof}
Write $\epsilon(i)=1$ for $i\ge0$ and $\epsilon(i)=0$ for $i<0$,
so $Pe_i=\epsilon(i)e_i$. For $X$ of bandwidth at most $N$,
\[
 [P,X]_{ij}=(\epsilon(i)-\epsilon(j))x_{ij}.
\]
The entry can be nonzero only for $i,j$ on opposite sides of the cut
with $|i-j|\le N$. Hence $[P,X]$ lies in the ideal of matrices with
finite support. For such a matrix $F$ and any $Y\in B$,
$\tr(FY)=\tr(YF)$ by a finite summation. In particular,
\[
 \omega(X,Y)+\omega(Y,X)
 =\tr([P,X]Y+X[P,Y])=\tr([P,XY])=0,
\]
since every diagonal entry of $[P,XY]$ vanishes. The derivation rule
and the same trace identity give
\[
 \begin{aligned}
 \omega(XY,Z)
 &=\tr([P,X]YZ)+\tr(X[P,Y]Z)\\
 &=\omega(X,YZ)+\omega(Y,ZX)
 =\omega(X,YZ)-\omega(ZX,Y).
 \end{aligned}
\]
Thus $H_\omega=0$, and the last identity in the proof of
Proposition~\ref{prop:cyclic-cocycle-extension} gives the Lie cocycle
identity.

For homogeneous matrices the trace vanishes unless the degrees sum
to zero. In opposite degrees $[P,fu^m]=f(\epsilon-\sigma^m\epsilon)u^m$,
whence
\[
 \omega(fu^m,gu^{-m})
 =\sum_{i\in\Z}(\epsilon(i)-\epsilon(i+m))f(i)g(i+m).
\]
For $m>0$ the difference of the two indicator functions is $-1$
on $-m\le i<0$ and zero elsewhere. It follows by skew-symmetry that
$\omega(u^m,u^n)=-m\delta_{m+n,0}$ for all $m,n\in\Z$. In particular,
\[
 [P,u]e_j=-\delta_{j,0}e_{-1},\qquad
 [P,u]u^{-1}e_j=-\delta_{j,-1}e_{-1},\qquad
 \omega(u,u^{-1})=-1.
\]
Every coboundary vanishes on the commuting pair $(u,u^{-1})$.
\end{proof}

\begin{theorem}\label{thm:ordinary-cohomology-large}
The map $\ell\mapsto[\chi_\ell]$ from $Q^*$ to
$H^2_{\mathrm{alg}}(\J,\C)$ is injective, and its image has trivial
intersection with the line $\C\cdot[\omega]$. In particular,
$H^2_{\mathrm{alg}}(\J,\C)$ is infinite-dimensional.
\end{theorem}

\begin{proof}
Every coboundary vanishes on the abelian diagonal subalgebra, as does
$\omega$. On diagonal pairs, $\chi_\ell(f,g)=\ell([f\,dg])$. Since
the classes $[f\,dg]$ span $Q$, a relation
$[\chi_\ell]=\lambda[\omega]$ forces $\ell=0$. Evaluation on
$(u,u^{-1})$ then gives $\lambda=0$ by Lemma~\ref{lem:cutoff}.
The dimension claim follows from
Proposition~\ref{prop:infinitely-many-differential-classes}.
\end{proof}

\section{Classification of cocycles and the universal central extension}\label{sec:exhaustion}

\subsection{Normalization and restriction to the diagonal algebra}

Write $\J_m=Au^m$. For $m\ne0$, the operator $1-\sigma^m$ maps $A$
onto $A$. Indeed, to solve $f(j)-f(j+m)=h(j)$, prescribe one value
of $f$ in each residue class modulo $|m|$ and extend by the recurrence
in both directions. Its kernel consists of the $|m|$-periodic
sequences, hence of the constants when $|m|=1$.

\begin{lemma}\label{lem:perfect-normalization}
The Lie algebra $\J$ is perfect. Every algebraic two-cocycle $c$ is
cohomologous to one supported on pairs of total degree zero.
Normalization preserves the values on all commuting pairs.
\end{lemma}

\begin{proof}
The two commutators
\[
 [f,u^m]=((1-\sigma^m)f)u^m,\qquad
 [gu,u^{-1}]=(1-\sigma^{-1})g
\]
range over $\J_m$ for $m\ne0$ and over $\J_0$, respectively.
Thus $[\J,\J]=\J$.

Put $t(j)=j$ and $H=-t$. Since $\sigma^m t=t+m$, the principal
grading is given by an inner derivation,
\begin{equation}\label{eq:inner-degree-derivation}
 [H,fu^m]=f(\sigma^m t-t)u^m=mfu^m.
\end{equation}
Apply the cocycle identity
\begin{equation}\label{eq:cocycle-identity-normalization}
 c([x,y],z)+c([y,z],x)+c([z,x],y)=0
\end{equation}
to $H,x,y$ with $x\in\J_m$ and $y\in\J_n$. By
\eqref{eq:inner-degree-derivation},
\begin{equation}\label{eq:key-normalization-identity}
 (m+n)c(x,y)=c(H,[x,y]).
\end{equation}
For $z=\sum_k z_k$, $z_k\in\J_k$, define
\begin{equation}\label{eq:normalizing-functional}
 \psi(z)=\sum_{k\ne0}\frac{c(H,z_k)}{k}.
\end{equation}
The sum is finite and $\psi$ vanishes on $A$. Since
$[x,y]\in\J_{m+n}$, equation~\eqref{eq:key-normalization-identity} gives
\begin{equation}\label{eq:normalized-cocycle}
 (c-\delta\psi)(x,y)=
 \begin{cases}
 c(x,y),&m+n=0,\\
 0,&m+n\ne0.
 \end{cases}
\end{equation}
For any commuting $x,y$, homogeneous or otherwise,
$\delta\psi(x,y)=\psi([x,y])=0$.
\end{proof}

\begin{lemma}\label{lem:diagonal-shift}
For any Lie two-cocycle $c$ on $\J$, the form $\beta(f,g)=c(f,g)$
on $A\times A$ satisfies
\[
 \beta(\sigma f,\sigma g)=\beta(f,g),\qquad \beta(1,f)=0.
\]
\end{lemma}

\begin{proof}
Centrality of $1$ gives $c([X,Y],1)=0$ by
\eqref{eq:cocycle-identity-normalization}. Perfectness then gives
$c(\J,1)=0$.

Let $p_i$ be the characteristic function of $2\Z+i$ for $i=0,1$,
and put $B_i=p_iBp_i$. The reindexing
\[
 \Phi_i:B_i\longrightarrow B,\qquad
 X\longmapsto (x_{2j+i,\,2k+i})_{j,k\in\Z}
\]
is an algebra isomorphism. Indeed,
\[
 \Phi_i(XY)_{jk}=\sum_{s\in\Z}x_{2j+i,\,2s+i}y_{2s+i,\,2k+i}
               =(\Phi_i(X)\Phi_i(Y))_{jk},
\]
and inserting zero rows and columns on $2\Z+1-i$ gives its inverse.
Thus $[B_i,B_i]=B_i$. Since the two corners commute, for $X,Y\in B_0$
and $Z\in B_1$ we have
\[
 c([X,Y],Z)=-c([Y,Z],X)-c([Z,X],Y)=0.
\]
It follows that
\begin{equation}\label{eq:diagonal-cross-vanishing}
 c(B_0,B_1)=0,\qquad \beta(p_0A,p_1A)=0.
\end{equation}
In particular,
\begin{equation}\label{eq:diagonal-parity-decomposition}
 \beta(f,g)=\beta(p_0f,p_0g)+\beta(p_1f,p_1g).
\end{equation}

To compare a summand with its translate, fix $i$ and take $f,g\in p_iA$.
The diagonal $g+\sigma g$ has the same value at each pair of indices
$j,j-1$ with $j\in2\Z+i$. Set
\[
 X=p_{1-i}u,\qquad Y=fu^{-1},\qquad Z=g+\sigma g.
\]
Using $\sigma^{\pm1}p_i=p_{1-i}$, we get
\begin{align*}
 [X,Y]&=p_{1-i}\sigma f-f\sigma^{-1}p_{1-i}=\sigma f-f,\\
 [Y,Z]&=f(\sigma^{-1}g-\sigma g)u^{-1}=0,\\
 [Z,X]&=p_{1-i}(g-\sigma^2g)u=0.
\end{align*}
The last two products vanish because their factors have disjoint
supports. The cocycle identity and \eqref{eq:diagonal-cross-vanishing}
now give
\begin{equation}\label{eq:parity-shift-invariance}
 0=\beta(\sigma f-f,g+\sigma g)
   =\beta(\sigma f,\sigma g)-\beta(f,g).
\end{equation}
As $\sigma$ interchanges $p_0A$ and $p_1A$, summing
\eqref{eq:parity-shift-invariance} over the two components of
\eqref{eq:diagonal-parity-decomposition} proves the assertion.
\end{proof}

\subsection{Opposite degrees and the normal form of a cocycle}

Suppose that $c$ has been normalized as in
Lemma~\ref{lem:perfect-normalization}. We shift the coefficient in
degree $-m$ so that the product of the two matrices is $fg$. Put
\[
 b_m(f,g)=c(fu^m,\sigma^{-m}(g)u^{-m}),\qquad
 \beta=b_0,\qquad L_m(h)=b_m(1,h).
\]
In particular $L_0=0$ by Lemma~\ref{lem:diagonal-shift}.

\begin{lemma}\label{lem:product-reduction}
For every $m\in\Z$ and $f,g\in A$,
\begin{equation}\label{eq:product-reduction-formula}
 b_m(f,g)=\beta(f,g)+L_m(fg).
\end{equation}
The diagonal restriction satisfies
\begin{equation}\label{eq:diagonal-leibniz}
 \beta(f,gh)=\beta(fg,h)+\beta(fh,g)\qquad(f,g,h\in A).
\end{equation}
\end{lemma}

\begin{proof}
For $m=0$ the first assertion follows from $L_0=0$.
Fix $m\ne0$ and $f,g,h\in A$. Take
\[
 x=f,\qquad y=gu^m,\qquad z=\sigma^{-m}(h)u^{-m},
 \qquad k=(1-\sigma^m)f.
\]
The three brackets are
\begin{align*}
 [x,y]&=g(f-\sigma^m f)u^m=gku^m,\\
 [y,z]&=gh-\sigma^{-m}(h)\sigma^{-m}(g)=(1-\sigma^{-m})(gh),\\
 [z,x]&=\sigma^{-m}(h)(\sigma^{-m}f-f)u^{-m}
        =\sigma^{-m}(hk)u^{-m}.
\end{align*}
Substitution into \eqref{eq:cocycle-identity-normalization} gives
\begin{equation}\label{eq:product-reduction-identity}
 b_m(gk,h)-b_m(g,hk)+\beta((1-\sigma^{-m})(gh),f)=0.
\end{equation}
By shift invariance,
\[
 \beta((1-\sigma^{-m})(gh),f)
 =\beta(gh,f)-\beta(gh,\sigma^m f)=\beta(gh,k).
\]
Thus, as $1-\sigma^m$ is onto, we have
\begin{equation}\label{eq:product-reduction-simplified}
 b_m(gk,h)-b_m(g,hk)+\beta(gh,k)=0
 \qquad(g,k,h\in A).
\end{equation}
Taking $g=1$ gives
$b_m(k,h)=L_m(hk)-\beta(h,k)=\beta(k,h)+L_m(kh)$.
Substitute this expression back into
\eqref{eq:product-reduction-simplified}. The terms $L_m(gkh)$ cancel,
leaving
\[
 \beta(gk,h)-\beta(g,hk)+\beta(gh,k)=0.
\]
Renaming the variables gives \eqref{eq:diagonal-leibniz}.
\end{proof}

The next observation reduces the remaining calculation to the pair of
degrees $1$ and $-1$.

\begin{lemma}\label{lem:one-degree}
Let $r$ be a two-cocycle supported in total degree zero. If
$r(A,A)=0$ and $r(u,\J_{-1})=0$, then $r=0$.
\end{lemma}

\begin{proof}
By Lemma~\ref{lem:product-reduction}, there are linear functionals
$M_k:A\to\C$ such that
\[
 r(fu^k,\sigma^{-k}(g)u^{-k})=M_k(fg),\qquad
 M_k(h)=r(u^k,\sigma^{-k}(h)u^{-k}).
\]
Our assumptions give $M_0=M_1=0$, so in particular
$r(\J_1,\J_{-1})=0$. For $k\in\Z$ and $f\in A$, use the triple
$(fu^{k-1},u,u^{-k})$ in the cocycle identity. Its brackets are
\[
 \begin{aligned}
 [fu^{k-1},u]&=((1-\sigma)f)u^k,\ \ \ \ \qquad [u,u^{-k}]=0,\\
 [u^{-k},fu^{k-1}]&=(\sigma^{-k}f-f)u^{-1}.
 \end{aligned}
\]
The third term vanishes by skew-symmetry and $M_1=0$. We obtain
\[
 0=r(((1-\sigma)f)u^k,u^{-k})=M_k((1-\sigma)f).
\]
Since $1-\sigma$ is onto, $M_k=0$ for every $k$. This proves the lemma.
\end{proof}

\begin{theorem}\label{thm:exhaustion}
Every algebraic two-cocycle on $\J$ has a unique expression
\[
 c=\lambda\omega+\chi_\ell+\delta\varphi,
 \qquad \lambda\in\C,\quad\ell\in Q^*,\quad\varphi\in\J^*.
\]
In particular $H^2_{\mathrm{alg}}(\J,\C)\cong\C\cdot[\omega]\oplus Q^*$.
The class parameters are
\[
 \lambda=-c(u,u^{-1}),\qquad
 \ell([f\,dg])=c(f,g)\quad(f,g\in A).
\]
\end{theorem}

\begin{proof}
Set $c_0=c-\delta\psi$ with $\psi$ given by
\eqref{eq:normalizing-functional}, and take $b_m,\beta,L_m$ for $c_0$.
By \eqref{eq:diagonal-leibniz} and $\beta(f,1)=0$, the assignment
$f\,dg\mapsto\beta(f,g)$ respects the defining relations of
$\Omega^1_{A/\C}$. Lemma~\ref{lem:diagonal-shift} makes the resulting
linear functional invariant under $\sigma$, hence it descends to a
functional $\ell\in Q^*$. We have
\[
 (c_0-\chi_\ell)(fu^m,\sigma^{-m}(g)u^{-m})=L_m(fg).
\]
In degree $1$ the corresponding value of $\omega$ is $s_1(fg)$,
where $s_1(h)=-h(-1)$ by Lemma~\ref{lem:cutoff}. Put
\[
 \lambda=-L_1(1),\qquad F=L_1-\lambda s_1,\qquad T=1-\sigma^{-1}.
\]
Then $F(1)=L_1(1)+\lambda=0$. As $T$ is surjective with kernel
$\C1$, the formula $\varphi_0(Th)=F(h)$ determines a unique
$\varphi_0\in A^*$. Extend it by zero on every nonzero degree. Since
\[
 [fu,\sigma^{-1}(g)u^{-1}]=T(fg),
\]
the cocycle
\[
 r=c_0-\chi_\ell-\lambda\omega-\delta\varphi_0
\]
vanishes on $\J_1\times\J_{-1}$. It vanishes on $A\times A$ and
is supported in total degree zero. Lemma~\ref{lem:one-degree} gives
$r=0$, so $\varphi=\psi+\varphi_0$ yields the asserted expression.

The commuting pairs $(u,u^{-1})$ and $(f,g)$, $f,g\in A$, determine
$\lambda$ and $\ell$ uniquely, since $\omega(u,u^{-1})=-1$ and the
classes $[f\,dg]$ span $Q$. Perfectness makes $\varphi\mapsto\delta\varphi$
injective.
\end{proof}

\begin{corollary}\label{cor:primitive}
Let $t(j)=j$ and $\lambda=-c(u,u^{-1})$. The unique functional in
Theorem~\ref{thm:exhaustion} is determined by
\[
 \varphi(fu^m)=-\frac{c(t,fu^m)}m\quad(m\ne0),\qquad
 \varphi((1-\sigma^{-1})h)=c(hu,u^{-1})+\lambda h(-1).
\]
\end{corollary}

\begin{proof}
On $(t,fu^m)$ with $m\ne0$ both cocycles vanish and
$[t,fu^m]=-mfu^m$. On $(hu,u^{-1})$ the bracket is $(1-\sigma^{-1})h$,
the cutoff value is $-h(-1)$, and the differential term is zero.
The second formula is well-defined because its right-hand side
vanishes on $\ker(1-\sigma^{-1})=\C1$.
\end{proof}

\subsection{Vector-valued cocycles and the universal central extension}\label{sec:universal}
Recall that $\Xi(fu^m,gu^{-m})=[f\,d(\sigma^m g)]$ and that $\Xi$
vanishes on all other pairs of homogeneous components. The proof of
Proposition~\ref{prop:cyclic-cocycle-extension} works in $Q$ itself,
since exact forms and shift differences vanish there. In particular,
\[
 \Xi(xy,z)-\Xi(x,yz)+\Xi(zx,y)=0\qquad(x,y,z\in B),
\]
and $\Xi$ is a Lie two-cocycle on $\J$.

\begin{theorem}\label{thm:coefficients}
For every complex vector space $V$ with trivial $\J$-action, every
$V$-valued two-cocycle has a unique expression
\[
 c=v\,\omega+L\circ\Xi+\delta\varphi,\qquad
 v\in V,\quad L\in\operatorname{Hom}_{\C}(Q,V),\quad
 \varphi\in\operatorname{Hom}_{\C}(\J,V).
\]
In particular,
\[
 H^2_{\mathrm{alg}}(\J,V)
 \cong\operatorname{Hom}_{\C}(\C\oplus Q,V).
\]
\end{theorem}

\begin{proof}
For every $\alpha\in V^*$ the scalar theorem applies to
$\alpha\circ c$. Put $v=-c(u,u^{-1})$ and set $L([f\,dg])=c(f,g)$.
Any relation among the generators $[f\,dg]$ gives the same relation
among their proposed images after applying every $\alpha\in V^*$,
hence also in $V$. This defines $L$ on $Q$.

Define $\varphi$ by the two formulas in Corollary~\ref{cor:primitive},
with $\lambda$ replaced by $v$. The second formula is well defined
because $c(hu,u^{-1})+h(-1)v=0$ for constant $h$. For each $\alpha$,
uniqueness in Theorem~\ref{thm:exhaustion} identifies the scalar
parameters as $\alpha(v)$, $\alpha\circ L$ and $\alpha\circ\varphi$.
Since $V^*$ separates points, the required identity and uniqueness hold
in $V$.
\end{proof}

\begin{theorem}\label{thm:universal}
Let $K=\C\oplus Q$. The Lie algebra
\[
 \JJ=\J\oplus\C\oplus Q,\qquad
 [(X,a,q),(Y,b,r)]=([X,Y],\omega(X,Y),\Xi(X,Y))
\]
is the universal central extension of $\J$, with kernel $K$.
Evaluation of $(\omega,\Xi)$ induces an isomorphism
$S:H_2(\J,\C)\xrightarrow{\sim} K$.
\end{theorem}

\begin{proof}
The cocycle identities give the Jacobi identity in $\JJ$.
Commutators of lifts of $f,g\in A$ are $(0,0,[f\,dg])$ and span the
$Q$-summand. The commutator of lifts of $u,u^{-1}$ is $(0,-1,0)$.
Thus the derived algebra contains $K$ and maps onto the perfect algebra
$\J$, so $\JJ$ is perfect.

For any central extension $0\to V\to E\to\J\to0$, choose a linear
section $s$ and set $c(X,Y)=[s(X),s(Y)]-s([X,Y])$.
Theorem~\ref{thm:coefficients} gives $c=v\omega+L\circ\Xi+\delta\varphi$.
Since $V$ is central,
\[
 [s(X)+\varphi(X),s(Y)+\varphi(Y)]
 =(s+\varphi)([X,Y])+v\,\omega(X,Y)+L(\Xi(X,Y)).
\]
It follows that $(X,a,q)\mapsto s(X)+\varphi(X)+a\,v+L(q)$ is a Lie
homomorphism to $E$ over $\J$. The difference of two such maps takes
values in $V$ and vanishes on commutators, hence is zero.

To identify the kernel with second homology, recall that the Lie
two-cycles are the elements $z=\sum_i X_i\wedge Y_i$ satisfying
$\sum_i[X_i,Y_i]=0$. The boundaries are spanned by the cyclic sums
$[X,Y]\wedge Z+[Y,Z]\wedge X+[Z,X]\wedge Y$. The cocycle identities
therefore give a well-defined map
\[
 S:H_2(\J,\C)\longrightarrow K,\qquad
 S([z])=\sum_i\bigl(\omega(X_i,Y_i),\Xi(X_i,Y_i)\bigr).
\]
Exactness of algebraic duality gives
$H^2_{\mathrm{alg}}(\J,\C)\cong H_2(\J,\C)^*$, under which
\[
 S^*:K^*\longrightarrow H^2_{\mathrm{alg}}(\J,\C),\qquad
 (\lambda,\ell)\longmapsto[\lambda\omega+\chi_\ell]
\]
is the isomorphism of Theorem~\ref{thm:exhaustion}. The full algebraic
dual detects both nonzero kernels and proper images, so $S$ is an
isomorphism. In particular,
\[
 S([u\wedge u^{-1}])=(-1,0),\qquad S([f\wedge g])=(0,[f\,dg])
 \quad(f,g\in A)\vspace*{-22pt}.
\]
\end{proof}

Together with Proposition~\ref{prop:infinitely-many-differential-classes}
and Theorem~\ref{thm:exhaustion}, this proves the classification and
dimension statements in Theorem~\ref{thm:main}. Its two vanishing
statements follow from Corollary~\ref{cor:polynomial-restriction-zero}
and Proposition~\ref{prop:discontinuous} below.

Commuting with the coordinate projections and with $u$ shows that
$Z(\J)=\C1$. We have $\Xi(1,X)=0$ because exact forms vanish
in $Q$, and $\omega(1,X)=0$ because $[P,1]=0$. Thus
\[
 Z(\JJ)=\C\cdot(1,0,0)\oplus(0\oplus\C\oplus Q).
\]

\section{Restrictions, continuity and positive-energy representations}\label{sec:applications}

\subsection{Orthogonal and symplectic Jacobi subalgebras}\label{sec:classical-jacobi}

The Jacobi algebras of types $B$, $C$ and $D$ occur in multicomponent
KP hierarchies~\cite{KvdL23} and in the construction of quasifinite
modules for classical subalgebras of $W_{1+\infty}$~\cite{KWY}.
Kac, Wang and Yan~\cite[Eq.~(1.2)]{KWY} use the projection $P_-$
onto the coordinates $j\le0$. Since $P_-=1-P+E_{00}$,
\[
 \tr([P_-,X]Y)=-\omega(X,Y)+[X,Y]_{00}.
\]
The last term is a coboundary.

For $l\in\Z$, define two $\C$-linear anti-involutions of the associative
algebra $B$ by
\[
 (\tau_l^sX)_{ij}=x_{l-j,l-i},\qquad
 (\tau_lX)_{ij}=(-1)^{i+j}x_{l-j,l-i}.
\]
Both preserve each homogeneous component $Au^m$. The three Lie
subalgebras
\[
 \begin{aligned}
 &
 \mathfrak b_J
 =\{X\in\J:\tau_0^sX=-X\},
 \ \ \ \ \ \ \ \ \ \ 
 \mathfrak c_J
 =\{X\in\J:\tau_{-1}X=-X\},\\
 &
 \mathfrak d_J
 =\{X\in\J:\tau_{-1}^sX=-X\}
 \end{aligned}
\]
are denoted by $\mathfrak o_J^{\mathrm{odd}}$, $\mathfrak{sp}_J$,
and $\mathfrak o_J^{\mathrm{even}}$, respectively, in
\cite[Section~2.2]{FIclassical}. On diagonals both maps act by
$(\rho_l f)(j)=f(l-j)$. The diagonal subalgebra is therefore
$A_l^-=\{f\in A:\rho_lf=-f\}$, with $l$ as above.
Write $\mathfrak g$ for any of the three algebras, with reflection
index $l$. The formula $\rho_l(f\,dg)=(\rho_l f)\,d(\rho_l g)$
defines an involution on $\Omega^1_{A/\C}$. Since
\[
 \rho_l(\sigma-1)=(\sigma^{-1}-1)\rho_l,\qquad
 \rho_l=\rho_0\sigma^l,
\]
it induces the same involution $\rho$ on $Q$ for all $l$.

\begin{lemma}\label{lem:reflected-differential-classes}
The classes $[f\,dg]$ with $f,g\in A_l^-$ span $Q^\rho$. Among these
classes there is a linearly independent family of cardinality $\cardc$.
\end{lemma}

\begin{proof}
If $f,g\in A_l^-$, then $\rho[f\,dg]=[(-f)\,d(-g)]=[f\,dg]$.
For the converse let $e$ be the indicator of $\{i:i>l/2\}$ and
put $e'=\rho_l e$, $e_0=1-e-e'$. For any idempotent $p\in A$,
\[
 (2p-1)\,dp=0,\qquad(2p-1)^2=1,
\]
so $dp=0$ and $p\,dg=d(pg)$. The idempotent $e_0$ vanishes or is
supported at a single fixed point. In either case $e_0 g$ is a
scalar multiple of $e_0$, giving $e_0\,dg=0$. Thus in $\Omega^1_{A/\C}$
we have
\[
 f\,dg=ef\,d(eg)+e'f\,d(e'g).
\]
Suppose $F,G$ are supported on the same one of these two half-lines.
Their reflections are supported on the other half-line. The mixed
terms $F\,d(\rho_l G)$ and $(\rho_l F)\,dG$ vanish by $ee'=0$.
Consequently
\[
 (1+\rho)[F\,dG]=[(F-\rho_l F)\,d(G-\rho_l G)].
\]
Both entries on the right belong to $A_l^-$. Since
$q=\tfrac12(1+\rho)q$ for $q\in Q^\rho$, the asserted spanning
property follows.

Take $a,b\in A_l^-$ from Lemma~\ref{lem:generic-sequence-field}. For
each real $s>0$, let
\begin{equation}\label{eq:odd-poles}
 b_s=\frac{b}{b^2+s^2}
     =\tfrac12\bigl((b-\mathrm i s)^{-1}+(b+\mathrm i s)^{-1}\bigr),
 \qquad q_s=[a\,db_s].
\end{equation}
Here $\mathrm i^2=-1$. The denominator is invertible since $b$ is
rational-valued, and $b_s\in A_l^-$ since the rational function is
odd. For distinct positive $s$ the pairs of poles $\{\mathrm i s,-\mathrm i s\}$
are disjoint and all poles lie outside $\mathbb Q$. For any finite set $T\subset\mathbb R_{>0}$ we have
\[
 \sum_{s\in T}c_s q_s
 =\tfrac12\sum_{s\in T}c_s
 \bigl([a\,d((b-\mathrm i s)^{-1})]+[a\,d((b+\mathrm i s)^{-1})]\bigr).
\]
By Proposition~\ref{prop:infinitely-many-differential-classes} this
vanishes only if every $c_s=0$. This family has cardinality $\cardc$.
\end{proof}

\begin{theorem}\label{thm:classical-infinite-H2}
Let $j:\mathfrak g\hookrightarrow\J$ be the inclusion. Under
the isomorphism $S$ of Theorem~\ref{thm:universal},
\[
 S(\im j_*)=\C\oplus Q^\rho,\qquad
 \ker j^*=\{(0,\ell)\in\C\oplus Q^*:\ell|_{Q^\rho}=0\}.
\]
The dimensions are
\[
 \dim_\C H_2(\mathfrak g,\C)=\cardc,\qquad
 \dim_\C H^2_{\mathrm{alg}}(\mathfrak g,\C)=\dim_\C\im j^*=2^{\cardc}.
\]
The restricted cutoff class is nonzero.
\end{theorem}

\begin{proof}
On $Au^m$ the two anti-involutions act by
\[
 \tau_l^s(fu^m)=\sigma^m(\rho_l f)u^m,\qquad
 \tau_l(fu^m)=(-1)^m\sigma^m(\rho_l f)u^m.
\]
Put $\epsilon_m=1$ in the orthogonal cases and $\epsilon_m=(-1)^m$
in the symplectic case. If $fu^m,gu^{-m}\in\mathfrak g$, then
\[
 \rho_l f=-\epsilon_m\sigma^{-m}f,\qquad
 \rho_l g=-\epsilon_m\sigma^m g .
\]
Using $\rho_l\sigma^m=\sigma^{-m}\rho_l$, we obtain
\[
 \rho[f\,d(\sigma^m g)]
 =[(\sigma^{-m}f)\,dg]=[f\,d(\sigma^m g)].
\]
Each homogeneous component of a matrix in $\mathfrak g$ lies in
$\mathfrak g$, and $\Xi$ pairs only opposite degrees. Hence
$S(\im j_*)\subseteq\C\oplus Q^\rho$. Conversely, for every
$f,g\in A_l^-$ the diagonal cycle $f\wedge g$ maps to $(0,[f\,dg])$.
Lemma~\ref{lem:reflected-differential-classes} thus gives the full
summand $0\oplus Q^\rho$.

For the scalar summand choose an $m$-periodic sequence $f$ with
the following values on one period.
\[
 \begin{array}{c|r|c|c}
 \mathfrak g & l & m & (f(0),\ldots,f(m-1))\\ \hline
 \mathfrak b_J & 0 & 3 & (0,1,-1)\\
 \mathfrak c_J & -1 & 2 & (1,-1)\\
 \mathfrak d_J & -1 & 2 & (1,-1)
 \end{array}
\]
In each case $\sigma^mf=f$ and $\rho_l f=-f$. The degree $m$ is
even in the symplectic case, so both $X=fu^m$ and $Y=fu^{-m}$ lie
in $\mathfrak g$ in all three cases. Their products in either order
are $f^2$, and
\[
 \omega(X,Y)=-\sum_{j=-m}^{-1} f(j)^2=-2,\qquad
 \Xi(X,Y)=[f\,df]=\tfrac12[d(f^2)]=0.
\]
Thus $X\wedge Y$ maps to $(-2,0)$. This proves the asserted image
and detects the restricted cutoff class. The dual map $j^*$ is
restriction of functionals along $j_*$, which gives its kernel.

The cycles $a\wedge b_s$ have independent images $(0,q_s)$. In
particular
\[
 \cardc\le\dim_\C\im j_*\le\dim_\C H_2(\mathfrak g,\C)
 \le\dim_\C\bigwedge\nolimits^2_\C\mathfrak g\le\cardc,
\]
where the last inequality follows from $|\J|=\cardc$. For each $r>0$, extend
the coordinate functional $q_s\mapsto\delta_{rs}$ from the span of
the family $(q_s)_{s>0}$ to $\ell_r\in Q^*$. Then
\begin{equation}\label{eq:classical-pairing}
 \chi_{\ell_r}(a,b_s)=\delta_{rs},\qquad \omega(a,b_s)=0.
\end{equation}

Over $\C$ the cohomology group is the algebraic dual of homology.
Moreover $\im j^*\cong(\im j_*)^*$ because every linear functional
on $\im j_*$ extends to $H_2(\J,\C)$. If $W$ has dimension $\cardc$,
a basis identifies $W^*$ with all functions from a set of size $\cardc$
to $\C$, so $|W^*|=\cardc^{\cardc}=2^{\cardc}>\cardc$. An infinite-dimensional complex vector space with basis of cardinality $\kappa$
has cardinality $\max(\kappa,\cardc)$, by counting its finite linear
combinations. Therefore $\dim_\C W^*=2^{\cardc}$. Applying this to
$H_2(\mathfrak g,\C)$ and to $\im j_*$ proves both remaining equalities.
\end{proof}

\begin{corollary}\label{cor:classical-standard-not-universal}
For each of the three subalgebras $\mathfrak g$, the one-dimensional
central extension defined by $\omega|_{\mathfrak g}$ fails to be
universal among ordinary algebraic central extensions.
\end{corollary}

\begin{proof}
A homomorphism over $\mathfrak g$ from this extension to the
extension defined by $\chi_{\ell_r}|_{\mathfrak g}$ would give
$\chi_{\ell_r}|_{\mathfrak g}=\lambda\omega|_{\mathfrak g}+\delta\varphi$
for some $\lambda\in\C$ and $\varphi\in\mathfrak g^*$. Evaluating on
$(a,b_r)$ contradicts \eqref{eq:classical-pairing}.
\end{proof}

This proves Theorem~\ref{thm:classical-main}. The computation determines
the image of $j_*$ and the kernel of $j^*$. Equality of the two
infinite dimensions in cohomology does not imply surjectivity of $j^*$.

\subsection{Polynomial diagonals and differential operators on the circle}\label{sec:polynomial}
Let $D=x\,d/dx$, let $\Dcal=\bigoplus_{k\in\Z} x^k\C[D]$ be the
algebra of differential operators on the circle, and put
$\mathfrak g_p=\Dcal p(D)$ for $0\ne p\in\C[D]$, with the commutator
bracket. For $p(D)=D$, the subalgebra $\Dcal D$ consists of the
operators that annihilate constants. Kac and Liberati~\cite{KLib}
used banded matrices to realize the unitary quasifinite highest
weight modules of its central extension $W_\infty$. For the
classification of irreducible quasifinite modules over $W_{1+\infty}$
and $W_\infty$, see Su~\cite{S} and Su and Xin~\cite{SX}, respectively.
For $\alpha\in\C$ let $\Dcal$ act on $x^\alpha\C[x,x^{-1}]$.
With respect to the basis $e_j=x^{j+\alpha}$ we have
\[
 \iota_\alpha(x^kF(D))e_j=F(\alpha+j)e_{j+k},\qquad
 \iota_\alpha(x^kF(D))=u^{-k}F(t+\alpha).
\]
Here $t(j)=j$. The map is injective since
a polynomial vanishing on $\alpha+\Z$ is zero.

\begin{corollary}\label{cor:polynomial-restriction-zero}
Each differential cocycle $\chi_\ell$ vanishes on the subalgebra
$\C[t][u,u^{-1};\sigma]$ of matrices with polynomial diagonals.
In particular, it vanishes on
$\iota_\alpha(\Dcal)$ and $\iota_\alpha(\mathfrak g_p)$ for all
$\alpha$ and $p$ as above.
\end{corollary}

\begin{proof}
Only pairs of opposite degrees contribute. For $F,G\in\C[t]$ the
differential form in \eqref{eq:wild-cocycle} is
\[
 F(t)\,d(G(t+m))=F(t)G'(t+m)\,dt=dH(t)
\]
for a polynomial antiderivative $H$. Its class in $Q$ is zero by
Lemma~\ref{lem:sequence-differences}.
\end{proof}

\begin{corollary}\label{cor:restriction-image}
For each $\alpha$, the image of
$\iota_\alpha^*:H^2_{\mathrm{alg}}(\J,\C)\to H^2_{\mathrm{alg}}(\Dcal,\C)$
is the line spanned by $[\iota_\alpha^*\omega]$. On $\mathfrak g_p$
the image is the span of the corresponding pullback and has dimension
at most one.
\end{corollary}

\begin{proof}
By Theorem~\ref{thm:main} and Corollary~\ref{cor:polynomial-restriction-zero}
every restriction is a multiple of the cutoff pullback. On $\Dcal$ this
class pairs to $1$ with the cycle $x\wedge x^{-1}$, since
$\iota_\alpha(x)=u^{-1}$ and $\iota_\alpha(x^{-1})=u$.
\end{proof}

\subsection{Continuity on diagonals and on fixed bandwidths}\label{sec:continuity}
Equip $\C$ with its usual or its discrete topology and $A=\C^\Z$
with the product topology. The finite-support sequences form a dense
subspace of $A$ in either case.

\begin{proposition}\label{prop:discontinuous}
For $\ell\in Q^*$, $\chi_\ell(X,Y)=0$ if either matrix has finite
support. For $\ell\ne0$, the restriction of $\chi_\ell$ to $A\times A$
fails to be separately continuous in the product topology, for either
the usual or the discrete topology on $\C$.
\end{proposition}

\begin{proof}
For an idempotent $e\in A$ we have $(2e-1)de=0$ and $(2e-1)^2=1$,
so $de=0$. In particular, for $\varepsilon_j=1_{\{j\}}$,
\[
 \varepsilon_j\,df=d(\varepsilon_j f)-f\,d\varepsilon_j
                 =d(f(j)\varepsilon_j)=0.
\]
Hence $f\,dg=0$ if $f$ or $g$ has finite support. Shifts preserve
finite support, so \eqref{eq:wild-cocycle} gives the first assertion.

For $\ell\ne0$ choose $f,g$ with $\ell([f\,dg])\ne0$. Writing
$f_N,g_N$ for their truncations to $[-N,N]$, we have
\[
 f_N\to f,\qquad g_N\to g,\qquad
 \chi_\ell(f_N,g)=\chi_\ell(f,g_N)=0\ne\chi_\ell(f,g).
\]
Thus continuity fails in each variable at this pair.
\end{proof}

\begin{corollary}\label{cor:no-continuous-representative}
If $\ell\ne0$, every representative of $[\lambda\omega+\chi_\ell]$
fails to be separately continuous on $A\times A$.
\end{corollary}

\begin{proof}
Diagonal matrices commute with one another and with $P$. All
coboundaries and $\omega$ therefore vanish on diagonal pairs, so every
representative restricts to $\chi_\ell|_{A\times A}$.
\end{proof}

Give $\J_{\le N}=\bigoplus_{|m|\le N}Au^m$ the finite product topology.
Write $C^q_{\mathrm{bw}}(\J,\C)$ for the alternating $q$-linear forms
jointly continuous on $\J_{\le N}^q$ for every $N$. Each entry of a
bracket on $\J_{\le N}\times\J_{\le N}$ is a finite sum of products
of entries. Hence the bracket is continuous into $\J_{\le 2N}$, and
these cochains form a subcomplex.

\begin{proposition}\label{prop:bandwidth-continuous}
For either topology on $\C$, inclusion into the algebraic cochain
complex induces an isomorphism
\[
 H^2_{\mathrm{bw}}(\J,\C)\ \xrightarrow{\ \sim\ }\
 \C\cdot[\omega]\ \subseteq H^2_{\mathrm{alg}}(\J,\C).
\]
\end{proposition}

\begin{proof}
On a fixed bandwidth only finitely many pairs of entries across the
cut contribute to $\omega$, so $\omega$ is jointly continuous there.
For a cocycle $c\in C^2_{\mathrm{bw}}(\J,\C)$ take its algebraic
normal form $c=\lambda\omega+\chi_\ell+\delta\varphi$. Its restriction
to the bandwidth-zero subspace is continuous, so
Corollary~\ref{cor:no-continuous-representative} gives $\ell=0$.

To show that $\delta\varphi$ is a coboundary in the continuous
subcomplex, first fix $m\ne0$. Corollary~\ref{cor:primitive} gives
$\varphi(fu^m)=-c(t,fu^m)/m$, which is continuous in $f$. In degree
zero the same corollary gives $\varphi|_A\circ T=F$, where
\[
 T=1-\sigma^{-1},\qquad F(h)=c(hu,u^{-1})+\lambda h(-1).
\]
The continuous map $T$ has a continuous linear right inverse $R$.
Solving $(Rh)(j)-(Rh)(j-1)=h(j)$ with $(Rh)(0)=0$ gives
\[
 (Rh)(j)=
 \begin{cases}
 \sum\limits_{k=1}^j h(k), & j>0,\\
 0, & j=0,\\
 -\sum\limits_{k=j+1}^0 h(k), & j<0.
 \end{cases}
\]
Each coordinate is a finite sum, proving continuity of $R$. As
$F$ is continuous, so is $\varphi|_A=F\circ R$. On $\J_{\le N}$ only finitely many degrees occur,
so $\varphi\in C^1_{\mathrm{bw}}(\J,\C)$. This proves that $[c]=\lambda[\omega]$
in the subcomplex. Evaluation on $(u,u^{-1})$ proves injectivity, completing
the proof of Theorem~\ref{thm:continuous-main}.
\end{proof}

\begin{remark}
Requiring total degree zero alone leaves every $\chi_\ell$ in the
complex. It is continuity on the bandwidth-zero subspace that forces
$\ell=0$. Continuity on the other subspaces enters in recovering
the primitive.
\end{remark}

\subsection{Central extensions and positive-energy representations}\label{sec:energy}

In the universal extension of Theorem~\ref{thm:universal}, write
$\widehat X=(X,0,0)$, $C=(0,1,0)$ and $Z(q)=(0,0,q)$. The two
summands of the kernel arise from the commutators
\begin{equation}\label{eq:energy-diagonal}
 [\widehat f,\widehat g]=Z([f\,dg])\quad(f,g\in A),\qquad
 [\widehat u,\widehat{u^{-1}}]=-C.
\end{equation}
The grading in \eqref{eq:inner-degree-derivation} lifts to
$\JJ$. Indeed, $\sigma t=t+1$ implies $\sigma(dt)=dt$.
For $f\in A$ choose $h$ with $f=(\sigma-1)h$. Since exact forms
vanish in $Q$,
\[
 [t\,df]=-[f\,dt]=-[(\sigma-1)(h\,dt)]=0.
\]
Thus $[\widehat t,\widehat{fu^m}]=-m\widehat{fu^m}$ for all $m$,
including $m=0$. We use the following algebraic definition of energy.

\begin{definition}
A positive-energy module is a $\JJ$-module
$V=\bigoplus_{n\ge0}V_n$ such that the extension kernel preserves each
$V_n$ and
\[
 \widehat{fu^m}\,V_n\subseteq V_{n-m}\qquad(f\in A,\ m\in\Z),
 \qquad V_j=0\quad(j<0).
\]
We call $V$ quasifinite if $\dim_\C V_n<\infty$ for every $n$.
\end{definition}

Energy here refers to the given grading. We do not require
$\widehat t$ to act semisimply or the $V_n$ to be its eigenspaces.

\begin{theorem}\label{thm:energy}
Every quasifinite positive-energy module factors uniquely through the
cutoff extension
\[
 \JJ/Z(Q)\cong\J\oplus\C C,\qquad
 [X+aC,Y+bC]=[X,Y]+\omega(X,Y)C.
\]
More generally, $Z(Q)$ annihilates every finite-dimensional subspace
of a $\JJ$-module that is invariant under all $\widehat f$
with $f\in A$.
\end{theorem}

For a nonzero finite-dimensional energy space $V_n$, suppose first
that $Z(q)$ acts on it by a scalar $\ell(q)$. Writing
$T_n(f)=\widehat f|_{V_n}$, we obtain
\[
 (\dim V_n)\ell([f\,dg])=\tr_{V_n}[T_n(f),T_n(g)]=0.
\]
Since the classes $[f\,dg]$ span $Q$, this gives $\ell=0$. For a
general central action, a nonzero nilpotent operator could also have
trace zero. The following lemma rules out such actions of $Z(Q)$.

\begin{lemma}\label{lem:energy-rank}
Let $E$ be a complex vector space and $\mathcal B:A\times A\to E$ a bilinear
map satisfying $\mathcal B(\sigma f,\sigma g)=\mathcal B(f,g)$. If its left radical
$R=\{f\in A:\mathcal B(f,A)=0\}$ has finite codimension, then $\mathcal B=0$.
\end{lemma}

\begin{proof}
The identity $\mathcal B(\sigma f,g)=\mathcal B(f,\sigma^{-1}g)$ gives $\sigma R=R$.
For every $\alpha\in\C^*$ the map $\sigma-\alpha$ is surjective on $A$.
Indeed, for $h\in A$ set $f(0)=0$ and solve
\[
 f(j+1)=\alpha f(j)+h(j)\quad(j\ge0),\qquad
 f(j)=\alpha^{-1}(f(j+1)-h(j))\quad(j<0).
\]
Hence $\bar\sigma-\alpha$ is surjective on $A/R$, where $\bar\sigma$
is induced by $\sigma$. If $A/R$ were nonzero, the automorphism
$\bar\sigma$ of this finite-dimensional complex space would have a
nonzero eigenvalue $\alpha$, a contradiction.
\end{proof}

\begin{proof}[Proof of Theorem~\ref{thm:energy}]
Let $W$ be a finite-dimensional subspace invariant under $\widehat A$
and let $T(f)=\widehat f|_W$. By \eqref{eq:energy-diagonal}, $W$ is
invariant under $Z(Q)$ and
\[
 \mathcal B(f,g)=[T(f),T(g)]=Z([f\,dg])|_W.
\]
In $Q$ we have $[(\sigma f)\,d(\sigma g)]=[f\,dg]$, so $\mathcal B$ is shift
invariant even though $W$ need not be invariant under $\widehat u$.
Its left radical contains $\ker T$ and hence has codimension at most
$(\dim W)^2$. Lemma~\ref{lem:energy-rank} gives $\mathcal B=0$. Since the
classes $[f\,dg]$ span $Q$, we obtain $Z(Q)W=0$. Applying this to
each $W=V_n$ proves the factorization. Uniqueness follows from
surjectivity of the quotient map.
\end{proof}

\begin{corollary}\label{cor:energy-ground}
If a positive-energy module is generated by a finite-dimensional
lowest energy space $V_0$, then $Z(Q)V=0$, even if higher energy
spaces are infinite-dimensional.
\end{corollary}

\begin{proof}
Theorem~\ref{thm:energy} gives $Z(Q)V_0=0$. For $q\in Q$ and
$x\in U(\JJ)$ we have $Z(q)xV_0=xZ(q)V_0=0$.
\end{proof}

\begin{remark}
The same proof works for $\Z$-graded modules with finite-dimensional
graded pieces. The two commutators in \eqref{eq:energy-diagonal} behave
differently on a single energy space. The diagonal operators preserve it,
whereas $\widehat u$ and $\widehat{u^{-1}}$ act between adjacent spaces.
In particular, for $v\in V_0$,
\[
 \widehat u\,\widehat{u^{-1}}v=-Cv,\qquad
 \widehat{u^{-1}}v\in V_1.
\]
Thus the trace argument places no such restriction on the cutoff charge.
\end{remark}

\subsection{Fermionic Fock modules and the common kernel}\label{sec:fock}

We use the semi-infinite wedge construction
of~\cite{KvdL03} and the normal ordering in~\cite[Appendix~A]{FIclassical}. We give the formulas for the present choice
of $P$ and verify the action on matrices with arbitrary diagonals.
Let $S_\circ=\Z_{<0}$, $h_i=1_{S_\circ}(i)$, and put
\[
 \mathcal S=\{S\subset\Z:|S\triangle S_\circ|<\infty\},
 \qquad \Fock=\bigoplus_{S\in\mathcal S}\C v_S .
\]
Here $\triangle$ denotes symmetric difference. Define the charge $r(S)$
and energy $d(S)$ of $v_S$ by
\[
 \begin{aligned}
 r(S)&=\sum_{i\in\Z}(1_S(i)-h_i)
      =|S\setminus S_\circ|-|S_\circ\setminus S|,\\
 d(S)&=\sum_{i\in\Z}i(1_S(i)-h_i)
      =\sum_{i\in S\triangle S_\circ}|i|.
 \end{aligned}
\]
Both sums are finite. Write $\Fock^{(r)}$ for the subspace of charge
$r$ and $\Fock^{(r)}_n$ for its energy-$n$ subspace. If $d(S)=n$, then
$S\triangle S_\circ\subseteq[-n,n]$. Hence $\dim\Fock^{(r)}_n<\infty$.

For $i\in\Z$ the number $N_i(S)=|\{s\in S:s>i\}|$ is finite. Define
creation and annihilation operators by
\[
 \begin{aligned}
 \psi_i v_S&=
 \begin{cases}
 (-1)^{N_i(S)}v_{S\cup\{i\}},&i\notin S,\\
 0,&i\in S,
 \end{cases}
 &
 \psi_i^* v_S&=
 \begin{cases}
 (-1)^{N_i(S)}v_{S\setminus\{i\}},&i\in S,\\
 0,&i\notin S .
 \end{cases}
 \end{aligned}
\]
For distinct indices, changing the occupancy of the larger one changes
the sign at the smaller one. At a single index exactly one order of
insertion and deletion is nonzero, and it restores the original vector.
Thus, with $\{T,U\}=TU+UT$ and $I=\mathrm{Id}_{\Fock}$,
\[
 \{\psi_i,\psi_j\}=\{\psi_i^*,\psi_j^*\}=0,\qquad
 \{\psi_i,\psi_j^*\}=\delta_{ij}I .
\]
Put
\begin{equation}\label{eq:fock-operators}
 D_{ij}=\psi_i\psi_j^*-\delta_{ij}h_i I,\qquad
 D(X)=\sum_{i,j\in\Z}x_{ij}D_{ij}\quad(X\in\J).
\end{equation}

\begin{lemma}\label{lem:fock-action}
The sum defining $D(X)$ is finite on each vector of $\Fock$, and
\begin{equation}\label{eq:fock-bracket}
 [D(X),D(Y)]=D([X,Y])-\omega(X,Y)I.
\end{equation}
Consequently $\pi(X,a,q)=D(X)-aI$ defines a $\JJ$-action on
$\Fock$, and each $\Fock^{(r)}$ is a quasifinite positive-energy module.
\end{lemma}

\begin{proof}
On $v_S$ we have $D_{ii}v_S=(1_S(i)-h_i)v_S$. For $i\ne j$, a
nonzero term requires $j\in S$ and $i\notin S$. Choose $M$ with
$S\triangle S_\circ\subseteq[-M,M]$. If $|i-j|\le N$ and
$|j|>M+N$, then $i,j$ are either both occupied or both empty.
Thus for each bandwidth bound $N$ only a fixed finite set of pairs can
contribute on $v_S$. This proves the first assertion.

Expanding the commutator and using the anticommutation relations gives
\[
 \begin{aligned}
 [\psi_i\psi_j^*,\psi_k\psi_l^*]
   &=\delta_{jk}\psi_i\psi_l^*-\delta_{li}\psi_k\psi_j^*,\\
 [D_{ij},D_{kl}]
   &=\delta_{jk}D_{il}-\delta_{li}D_{kj}
      +\delta_{jk}\delta_{il}(h_i-h_j)I.
 \end{aligned}
\]
For finite-support matrices the scalar part is therefore
\[
 \sum_{i,j}(h_i-h_j)x_{ij}y_{ji}
 =-\sum_{i,j}(P_{ii}-P_{jj})x_{ij}y_{ji}=-\omega(X,Y).
\]
Let $X_L,Y_L$ be the square truncations to $[-L,L]$, extended by zero.
For each $v\in\Fock$, $D(Y_L)v$ eventually equals $D(Y)v$, and then
$D(X_L)D(Y_L)v$ eventually equals $D(X)D(Y)v$. The same holds with
$X,Y$ interchanged. The matrices $[X_L,Y_L]$ have a common bandwidth
bound and agree eventually with $[X,Y]$ at each fixed entry.
The finite set of relevant entries on $v$ therefore gives
$D([X_L,Y_L])v=D([X,Y])v$ for all sufficiently large $L$. The cutoff
sum also stabilizes since only entries crossing the cut contribute.
This proves \eqref{eq:fock-bracket} on $\Fock$.

Equation~\eqref{eq:fock-bracket} agrees with the central action
$\pi(C)=-I$, $\pi(Z(q))=0$. In particular
$[D(u),D(u^{-1})]=I$. Each move $j\mapsto i$ preserves charge and
changes the energy by $i-j$. For $fu^m$ we have $i-j=-m$, so
$D(fu^m)\Fock^{(r)}_n\subseteq\Fock^{(r)}_{n-m}$, as required.
\end{proof}

\begin{theorem}\label{thm:fock-kernel}
For every $r\in\Z$ the charge sector $\Fock^{(r)}$ is irreducible.
The kernel of $\pi_r=\rho_{\Fock^{(r)}}$ in $\JJ$ is
\begin{equation}\label{eq:charge-kernel}
 \ker\pi_r=Z(Q)\oplus\C(\widehat 1+rC).
\end{equation}
For distinct $r,s\in\Z$ and $\mathcal P$ as in Theorem~\ref{thm:energy-main},
\[
 \bigcap_{V\in\mathcal P}\ker\rho_V
 =\ker\pi_r\cap\ker\pi_s=Z(Q).
\]
\end{theorem}

\begin{proof}
By Lemma~\ref{lem:fock-action} each charge sector is a quasifinite
positive-energy module. Every charge occurs, since $\{i\in\Z:i<r\}$ has charge $r$.
Let $W$ be a nonzero submodule of $\Fock^{(r)}$ and choose
$0\ne w=\sum_{a=1}^k c_a v_{S_a}\in W$ with distinct $S_a$ and
all $c_a\ne0$. The operators $P_i'=D_{ii}+h_i I$ preserve $W$ and
satisfy $P_i'v_S=1_S(i)v_S$. For each $a>1$ choose
$i_a\in S_1\triangle S_a$. Use $P_{i_a}'$ if $i_a\in S_1$ and
$I-P_{i_a}'$ otherwise. The product of these commuting projections
sends $w$ to $c_1v_{S_1}$. Thus $v_{S_1}\in W$.
For $S$ of the same charge, $S_1\setminus S$ and $S\setminus S_1$ are
finite sets of equal size. Pair their elements and move each occupied
site in the first set to its partner in the second by a $D_{ij}$.
The product maps $v_{S_1}$ to $\pm v_S$, proving irreducibility.

Suppose $(X,a,q)\in\ker\pi_r$. Given $i\ne j$, choose a set $S$ of
charge $r$ containing $j$ and omitting $i$. Start with the set
$\{k:k<r\}$, impose the two conditions, then restore the charge by
adding or deleting sites away from $i,j$. There are infinitely many
available sites for either operation. Set
$S'=(S\setminus\{j\})\cup\{i\}$. In $\pi_r(X,a,q)v_S$, only
$D_{ij}$ contributes to the coefficient of $v_{S'}$, which is
$\pm x_{ij}$. Hence $X$ is diagonal, say $X=f$. Its action satisfies
\[
 \sum_k f(k)(1_S(k)-h_k)=a
 \qquad\text{for every $S$ of charge $r$}.
\]
Subtracting the equations for $S'$ and $S$ gives $f(i)-f(j)=0$.
Thus $f=d1$ for some $d\in\C$ and $a=dr$. Conversely
$D(1)|_{\Fock^{(r)}}=rI$, proving \eqref{eq:charge-kernel}.

For $r\ne s$ the two lines $\C(\widehat 1+rC)$ and
$\C(\widehat 1+sC)$ intersect trivially modulo $Z(Q)$. Consequently
\[
 Z(Q)\subseteq\bigcap_{V\in\mathcal P}\ker\rho_V
 \subseteq\ker\pi_r\cap\ker\pi_s=Z(Q),
\]
where the first inclusion is Theorem~\ref{thm:energy}.
\end{proof}

In particular, the representation on $\Fock^{(0)}\oplus\Fock^{(1)}$
is faithful on the cutoff quotient. The isomorphism
\[
 \JJ\Big/\Bigl(\bigcap_{V\in\mathcal P}\ker\rho_V\Bigr)
 \ \cong\ \J\oplus\C C
\]
identifies this quotient as a central extension of $\J$.

\subsection{Positive-energy modules with prescribed central character}
\label{sec:induction}
For $0\ne\ell\in Q^*$ the relation $[\widehat f,\widehat g]=Z([f\,dg])$
prevents all lifts of diagonal matrices from acting by scalars on
a nonzero ground space with character $\ell$. We prescribe
the actions of $\widehat 1$ and $\widehat t$ and allow the remaining
diagonal operators to generate the ground space.

\begin{theorem}\label{thm:arbitrary-chars}
For any $c,\gamma,\Delta\in\C$ and $\ell\in Q^*$ there is an
irreducible positive-energy $\JJ$-module $V=\bigoplus_{n\ge0}V_n$
with $V_0\ne0$ and
\[
 C|_V=cI,\qquad Z(q)|_V=\ell(q)I,\qquad
 \widehat 1|_V=\gamma I,\qquad
 \widehat t|_{V_n}=(\Delta+n)I.
\]
If $\ell\ne0$, every nonzero energy space of any positive-energy
module with this central character is infinite-dimensional.
\end{theorem}

\begin{proof}
For $m\ne0$ let $\JJ_m=\{\widehat{fu^m}:f\in A\}$. Define
\[
 \mathfrak n_\pm=\bigoplus_{m>0}\JJ_{\pm m},\qquad
 \mathfrak p=\mathfrak n_+\oplus\C\widehat 1\oplus\C\widehat t
             \oplus\C C\oplus Z(Q).
\]
Since $[\widehat t,\widehat{fu^m}]=-m\widehat{fu^m}$ and the kernel
is concentrated in degree zero, $[\mathfrak p,\mathfrak p]\subseteq
\mathfrak n_+$. Hence $\mathfrak p$ has a one-dimensional module
$\C_\theta$ with
\[
 \theta(\mathfrak n_+)=0,\quad
 \theta(\widehat 1)=\gamma,\quad\theta(\widehat t)=\Delta,\quad
 \theta(C)=c,\quad\theta(Z(q))=\ell(q).
\]
Form the induced module
\[
 M=U(\JJ)\otimes_{U(\mathfrak p)}\C_\theta,\qquad v=1\otimes1 .
\]
Choose a vector space complement $A'$ of $\C1+\C t$ in $A$.
Order homogeneous bases of $\mathfrak n_-$ and $\widehat{A'}$ before
a basis of $\mathfrak p$. By the Poincar\'e--Birkhoff--Witt theorem
$U(\JJ)$ is free as a right $U(\mathfrak p)$-module, and $M$ has a
basis of ordered monomials
\[
 x_1\cdots x_k\,\widehat f_1\cdots\widehat f_b\,v,\qquad
 x_i\in\JJ_{-m_i},\quad m_i>0,\quad f_j\in A',
\]
where the factors are taken from the chosen bases. The empty monomial
shows that $v\ne0$. The monomials with $k=0$ form a basis of the
degree-zero subspace. The central operators have the prescribed scalar
actions on this cyclic module. Commuting $\widehat t$ through the
monomial gives the eigenvalue $\Delta+\sum_i m_i$, since
$[\widehat t,\widehat f_j]=0$. Thus
\[
 M=\bigoplus_{n\ge0}M_n,\qquad M_n=\ker(\widehat t-(\Delta+n)I).
\]
The bracket with $\widehat t$ gives
$\widehat{fu^m}M_n\subseteq M_{n-m}$ for $f\in A$, with negative subscripts
interpreted as zero.

Every submodule $W\subseteq M$ is graded. Indeed, if
$w=\sum_{n\in F}w_n\in W$ with $F\subset\Z_{\ge0}$ finite and
$w_n\in M_n$, then
\[
 w_n=\prod_{\substack{k\in F\\k\ne n}}
 \frac{\widehat t-(\Delta+k)I}{n-k}\,w\ \in W.
\]
No proper submodule contains $v$, so the union of any chain of proper
submodules is proper. Zorn's lemma gives a maximal proper submodule $W$.
The simple quotient $V=M/W$ inherits the grading and has nonzero
ground vector $v+W$.

Finally, any nonzero finite-dimensional energy space is invariant
under the lifted diagonals. By Theorem~\ref{thm:energy}, $Z(Q)$
annihilates it. For scalar action by $\ell$ this forces $\ell=0$.
\end{proof}

Theorems~\ref{thm:energy}, \ref{thm:fock-kernel} and
\ref{thm:arbitrary-chars} prove Theorem~\ref{thm:energy-main}.

\section{Comparison in low degrees}\label{sec:comparison}

\subsection{The full Jacobi algebra}

The formula for the cohomology ring in~\cite[Theorem~1(a)]{FT} has a single
generator in degree two. For $R=k=\C$, the homology formula
in~\cite[Corollary~7.12]{FI} gives $H_2(\J,\C)\cong\C$, and
\cite[Theorem~7.14]{FI} describes the corresponding extension as
universal. For the algebraic Chevalley--Eilenberg complex,
Theorems~\ref{thm:exhaustion} and~\ref{thm:universal} give
\[
 H^2_{\mathrm{alg}}(\J,\C)=\C\cdot[\omega]\oplus
     \{[\chi_\ell]:\ell\in Q^*\},\qquad
 H_2(\J,\C)\cong\C\oplus Q.
\]
Projection of the kernel onto the first summand recovers the cutoff
extension. Its class spans $H^2_{\mathrm{bw}}(\J,\C)$ by
Proposition~\ref{prop:bandwidth-continuous}.
This last statement concerns the cochain complex defined in
Section~\ref{sec:continuity}. The formulation of~\cite[Theorem~1(a)]{FT}
does not specify this continuity condition.

\paragraph{The inverse limit of coefficient complexes.}
We examine the passage to the inverse limit preceding
\cite[Eq.~(5.3), p.~843]{FI}. Write $C_n(A,M)=M\otimes_\C A^{\otimes n}$
for the algebraic Hochschild chains. Denote their homology by
$\HH_n(A,M)$ and write $\HH_n(A)=\HH_n(A,A)$.
Let $\C_j$ be the one-dimensional
$A$-bimodule on which both actions are evaluation at $j$, and set
$A_N=\prod_{|j|\le N}\C_j$. The coordinate projections induce
\[
 \kappa_\bullet:C_\bullet(A,A)\longrightarrow
 L_\bullet:=\varprojlim_N C_\bullet(A,A_N)
          \cong\prod_{j\in\Z} C_\bullet(A,\C_j).
\]
In degree one, $\kappa_1$ sends $\sum_{r=1}^s f_r\otimes g_r$ to
$(\sum_{r=1}^s f_r(j)g_r)_{j\in\Z}$ under the identification
$L_1=\prod_{j\in\Z}A$. The entries of this family lie in the span of
$g_1,\ldots,g_s$. Thus the family of coordinate idempotents
$(\varepsilon_j)_{j\in\Z}$ lies outside the image of $\kappa_1$.

We can also compute the induced map on first homology. Write $1_j$
for the standard generator of $\C_j$. Since
$\varepsilon_j g=g(j)\varepsilon_j$, the Hochschild boundary $b_{\mathrm{Hoch}}$ satisfies
\[
 \begin{aligned}
 b_{\mathrm{Hoch}}(1_j\otimes\varepsilon_j\otimes g)
 &=1_j\otimes g-1_j\otimes\varepsilon_jg
                    +g(j)1_j\otimes\varepsilon_j =1_j\otimes g.
 \end{aligned}
\]
Applying this identity in each coordinate gives $H_1(L_\bullet)=0$,
in agreement with the Mittag--Leffler calculation for the inverse limit.

On the other hand, the map $f\otimes g\mapsto f\,dg$ induces
$\HH_1(A)\cong\Omega^1_{A/\C}$. Indeed, all one-chains are
cycles by commutativity, and the boundaries
$fh\otimes g-f\otimes hg+gf\otimes h$ impose the Leibniz rule,
including $f\otimes 1=0$ in homology. Choose $a,b$ as in
Proposition~\ref{prop:infinitely-many-differential-classes}. The
class of $a\otimes b$ is nonzero even after taking shift coinvariants,
since it maps to $[a\,db]\ne0$ in $Q$. Yet
\[
 \kappa_1(a\otimes b)
 = b_{\mathrm{Hoch}}\bigl((a(j)1_j\otimes\varepsilon_j\otimes b)_{j\in\Z}\bigr).
\]
Thus $\kappa_\bullet$ does not induce an isomorphism in degree one.
For algebraic tensor products this rules out the identification
of $\HH_1(A)$ with $\varprojlim_N\HH_1(A,A_N)$ used in
the derivation of~\cite[Eq.~(5.3)]{FI}.

\paragraph{First Hochschild homology of the banded matrix algebra.}
The formulas in~\cite[Theorem~3]{FT} and~\cite[Corollary~7.4]{FI}
give $\HH_1(B)\cong\C$. The cocycles of Section~\ref{sec:construction}
allow us to compute this group directly for algebraic chains.

\begin{proposition}\label{prop:comparison-hh}
Evaluation of $(\omega,\Xi)$ on Hochschild one-cycles induces an
isomorphism $\HH_1(B)\xrightarrow{\sim}\C\oplus Q$.
\end{proposition}

\begin{proof}
Both forms vanish on Hochschild boundaries by
Lemma~\ref{lem:cutoff} and Section~\ref{sec:universal}.
The cycles $u\otimes u^{-1}$ and $f\otimes g$, $f,g\in A$, map to
$(-1,0)$ and $(0,[f\,dg])$, respectively. These elements span the target.

For injectivity, let $\nu$ be a linear functional on $\HH_1(B)$.
Pull it back to the space of one-cycles and extend it linearly to
$B\otimes_\C B$. Write $\Phi(x,y)$ for its value on $x\otimes y$.
It vanishes on all boundaries, so
\[
 \Phi(xy,z)-\Phi(x,yz)+\Phi(zx,y)=0.
\]
Putting $x=1$ gives $\Phi(y,z)+\Phi(z,y)=\Phi(1,yz)$.
Interchanging $y$ and $z$ gives $\Phi(1,[y,z])=0$. Since
$[B,B]=B$ by Lemma~\ref{lem:perfect-normalization}, $\Phi$ is
skew-symmetric. The identity at the end of the proof of
Proposition~\ref{prop:cyclic-cocycle-extension} shows that $\Phi$ is a Lie two-cocycle. Theorem~\ref{thm:exhaustion} gives
\[
 \Phi(x,y)=\lambda\omega(x,y)+\ell(\Xi(x,y))+\varphi([x,y]).
\]
The last term sums to zero on each Hochschild one-cycle
$\sum_i x_i\otimes y_i$, since $\sum_i[x_i,y_i]=0$. Thus every
$\nu$ factors through the displayed evaluation map. Linear functionals
separate points, proving injectivity.
\end{proof}

\paragraph{The two terms in total degree one.}
The spectral sequence for a smash product provides a second calculation
of $\HH_1(B)$. It also locates the contribution of the diagonal
one-forms in the argument of~\cite{FI}.

\begin{proposition}\label{prop:comparison-ss}
For $B=A[u,u^{-1};\sigma]$ the Hochschild homology spectral sequence
has
\[
 E^2_{p,q}=H_p(\Z,\HH_q(A))\ \Longrightarrow\ \HH_{p+q}(B),
\]
where the generator of $\Z$ acts by the simultaneous shift.
In total degree one it yields a short exact sequence
\begin{equation}\label{eq:comparison-short}
 0\longrightarrow Q\longrightarrow\HH_1(B)
   \longrightarrow A^\sigma\longrightarrow0,\qquad A^\sigma=\C1.
\end{equation}
\end{proposition}

\begin{proof}
Apply the spectral sequence in~\cite[Theorem~4.1 and p.~842]{FI}
to the smash product $B=A\#\C[\Z]$ with coefficients in $B$.
The acting group is generated by $u$, and its action is conjugation
on the coefficient and the shift on each $A$-factor. The initial
coefficient groups for group homology are $\HH_q(A,B)$. As an
$A$-bimodule $B=\bigoplus_{m\in\Z}Au^m$. Since tensor product
commutes with direct sums, the chain complex splits by $m$ and
\[
 \HH_q(A,B)=\bigoplus_{m\in\Z}\HH_q(A,Au^m).
\]
To compute the summands put $A^e=A\otimes_\C A^{\mathrm{op}}$. It
is commutative, and the element $\xi=t\otimes1-1\otimes t$ acts
by zero on $A$. On $Au^m$ its action is
\[
 \xi\cdot(fu^m)=tfu^m-fu^m t=f(t-\sigma^m t)u^m=-mfu^m .
\]
The two actions of $\xi$ on
$\operatorname{Tor}^{A^e}_q(A,Au^m)=\HH_q(A,Au^m)$ coincide.
Indeed, multiplication by $\xi$ on a free resolution of $A$ lifts
the zero map of $A$ and is therefore chain homotopic to zero.
After tensoring over $A^e$ this chain map is also multiplication
by $\xi$ on the coefficient module. Hence $-m$ annihilates the
summand, which must vanish when $m\ne0$.

The remaining summand is $\HH_q(A)$. On its chains the generator
acts by
\[
 f_0\otimes\cdots\otimes f_q\longmapsto
 \sigma f_0\otimes\cdots\otimes\sigma f_q .
\]
For a $\C[\Z]$-module $M$ with generator acting by $\sigma$, the
resolution of the trivial module over $\C[z,z^{-1}]$ is
\[
 0\longrightarrow\C[z,z^{-1}]
 \xrightarrow{\ z-1\ }\C[z,z^{-1}]
 \xrightarrow{\ z\mapsto1\ }\C\longrightarrow0 .
\]
It gives $H_0(\Z,M)=M/(\sigma-1)M$, $H_1(\Z,M)=M^\sigma$ and
$H_p(\Z,M)=0$ for $p\ge2$. Only columns $0$ and $1$ remain, so
no differential on or after the second page can be nonzero.
Using $\HH_0(A)=A$ and $\HH_1(A)=\Omega^1_{A/\C}$, we get
\[
 E^\infty_{0,1}=E^2_{0,1}=Q,\qquad
 E^\infty_{1,0}=E^2_{1,0}=A^\sigma .
\]
The two steps of the homological filtration give
\eqref{eq:comparison-short}. A shift-invariant sequence is constant.
\end{proof}

The inclusion $A\hookrightarrow B$ realizes the summand in bidegree
$(0,1)$ explicitly. By Proposition~\ref{prop:comparison-hh}, the induced
map $\HH_1(A)\to\HH_1(B)$ sends $f\,dg$ to $(0,[f\,dg])$.
It therefore factors through the injection $Q\to\C\oplus Q$ given by
$q\mapsto(0,q)$. The Mittag--Leffler calculation computes the
homology of $L_\bullet$ correctly. Replacing $C_\bullet(A,A)$ by
$L_\bullet$ before taking shift coinvariants removes precisely this
degree-one contribution.

\subsection{The orthogonal and symplectic subalgebras}

For $R=\C$ with the identity involution,
\cite[Corollary~4.7]{FIclassical} gives
$H_2(\mathfrak g,\C)\cong\mathrm{HD}_0(\C)\cong\C$ for each of
$\mathfrak b_J,\mathfrak c_J,\mathfrak d_J$.
The calculation leading to that corollary uses the Hochschild
suspension for $J(R)$ in~\cite[Section~4.3]{FIclassical}.
Proposition~\ref{prop:comparison-hh} shows that this suspension
cannot be an isomorphism for algebraic chains, since $\HH_0(\C)$
is one-dimensional and $\HH_1(B)$ is infinite-dimensional.

The central extension in~\cite[Theorem~4.8]{FIclassical} can be
compared directly with our restriction. With $P$ as in
Section~1, its defining cocycle is
\[
 \begin{aligned}
 \Psi(X,Y)&=\tr\bigl([PXP,PYP]-P[X,Y]P\bigr)\\
 &=\tr\bigl(PY(1-P)XP-PX(1-P)YP\bigr)=-\omega(X,Y).
 \end{aligned}
\]
The trace on the first line is taken after subtraction. Both products
on the second line have finite support. Thus the two classes span
the same nonzero line in cohomology. For the diagonal cycles in
Theorem~\ref{thm:classical-infinite-H2}, however,
\[
 \Psi(a,b_s)=0,\qquad \chi_{\ell_r}(a,b_s)=\delta_{rs}.
\]
Here $r,s>0$ and the $b_s$ are the odd rational functions
in~\eqref{eq:odd-poles}. Thus the kernel of evaluation by $\Psi$
contains $\cardc$ independent homology classes.
Theorem~\ref{thm:classical-infinite-H2} identifies the entire image of
second homology in $H_2(\J,\C)$. In particular the scalar extension
defined by $\Psi$ cannot be universal in the algebraic category.

\subsection{The Tate endomorphism algebra}

Let $V=\C((z))$ with its Tate topology over the discrete field $\C$,
and put $E=\operatorname{End}_{\mathrm{Tate}}(V)$. Banded matrices act
on Laurent series by identifying the $j$th coordinate with the
coefficient of $z^j$. A matrix of bandwidth $N$ maps
$z^k\C[[z]]$ into $z^{k-N}\C[[z]]$, giving an inclusion
$\iota:B\hookrightarrow E$. We use algebraic chains for both algebras.

Braunling's computation for $E$ in~\cite[Corollary~10]{Braunling} gives
\[
 E/[E,E]=\mathrm{HC}_0(E)=0,\qquad \mathrm{HC}_1(E)\cong\C.
\]
Grouping exponents by their residues modulo five gives an isomorphism
of Tate spaces
\[
 V=\bigoplus_{r=0}^{4}z^r\C((z^5))\cong V^{\oplus5}.
\]
Hence $E\cong M_5(E)$. Since $E$ is free over the field $\C$,
we can apply Kassel and Loday~\cite[Corollary~1.9, p.~124]{KL} in
matrix size five to obtain
\[
 H_2(E^-,\C)\cong H_2(\mathfrak{gl}_5(E),\C)
 \cong \mathrm{HC}_1(E)\oplus\bigwedge_{\C}^{2}(E/[E,E])\cong\C.
\]
Kassel and Loday write $\mathrm{HC}_2$ for what we denote by $\mathrm{HC}_1$.

The comparison in~\cite[Corollary~12]{Braunling} also uses the
homology formula for the banded algebra in~\cite{FI}.
By Theorem~\ref{thm:universal}, $H_2(\J,\C)$ and $H_2(E^-,\C)$ have
different dimensions. We can describe the map induced by $\iota$
explicitly.

\begin{proposition}\label{prop:comparison-tate}
Under the identification $H_2(\J,\C)\cong\C\oplus Q$ of
Theorem~\ref{thm:universal}, the map
$\iota_*:H_2(\J,\C)\to H_2(E^-,\C)$ is surjective with kernel
$0\oplus Q$.
\end{proposition}

\begin{proof}
Write $V=V_+\oplus V_-$, with $V_+=\C[[z]]$ and
$V_-=z^{-1}\C[z^{-1}]$, and let $P$ project onto $V_+$.
For $X\in E$ the block $(1-P)XP$ has finite rank, since its
restriction to $V_+$ kills $z^N\C[[z]]$ for some $N\ge0$ by continuity.
Put $T_X=PXP|_{V_+}$. The operator
\[
 D(X,Y)=T_{[X,Y]}-[T_X,T_Y]
       =\bigl(PX(1-P)YP-PY(1-P)XP\bigr)|_{V_+}
\]
has finite rank. The Jacobi identities in $E^-$ and
$\operatorname{End}(V_+)^-$ give
\[
 \sum_{\mathrm{cyc}} D([X,Y],Z)
       =-\sum_{\mathrm{cyc}}[D(X,Y),T_Z].
\]
The trace of each commutator on the right is zero, so
$\omega_E(X,Y)=\tr_{V_+}D(X,Y)$ is a Lie two-cocycle. The compression
formula above gives $\iota^*\omega_E=\omega$.
In particular, $\omega_E$ takes the value $-1$ on the image of the
cycle $u\wedge u^{-1}$. Evaluation by $\omega_E$ therefore identifies
the one-dimensional space $H_2(E^-,\C)$ with $\C$. In this coordinate
$\iota_*$ is the projection $(c,q)\mapsto c$.
\end{proof}

\backmatter

\section*{Statements and Declarations}

\noindent\textbf{Funding.}
Yucai Su was supported in part by the National Natural Science Foundation of
China (Grant No.~12671036).

\medskip\noindent\textbf{Competing interests.}
The authors declare that they have no competing financial or non-financial
interests relevant to this work.

\medskip\noindent\textbf{Data availability.}
No datasets were generated or analysed in this theoretical study.

\medskip\noindent\textbf{Use of generative artificial intelligence.}
The authors used ChatGPT (OpenAI) to discuss mathematical arguments
and to assist with drafting and editing the manuscript, including the
proofs. The authors take responsibility for the mathematical arguments
and the final text.


\begin{thebibliography}{99}
\raggedright
\setlength{\itemsep}{0.38\baselineskip}
\interlinepenalty=10000

\bibitem{KvdL03}
Kac, V.G., van de Leur, J.W.:
The $n$-component KP hierarchy and representation theory.
J. Math. Phys. \textbf{44}, 3245--3293 (2003).
\mbox{\url{https://doi.org/10.1063/1.1590055}}

\bibitem{KvdL23}
Kac, V., van de Leur, J.:
Multicomponent KP type hierarchies and their reductions, associated
to conjugacy classes of Weyl groups of classical Lie algebras.
J. Math. Phys. \textbf{64}, 091702 (2023).
\mbox{\url{https://doi.org/10.1063/5.0157794}}

\bibitem{Alexandrov}
Alexandrov, A.:
Enumerative geometry, tau-functions and Heisenberg--Virasoro algebra.
Commun. Math. Phys. \textbf{338}, 195--249 (2015).
\mbox{\url{https://doi.org/10.1007/s00220-015-2379-8}}

\bibitem{KR}
Kac, V., Radul, A.:
Quasifinite highest weight modules over the Lie algebra of differential
operators on the circle. Commun. Math. Phys. \textbf{157}, 429--457 (1993).
\mbox{\url{https://doi.org/10.1007/BF02096878}}


\bibitem{S}
Su, Y.: Classification of quasifinite modules over the
Lie algebras of Weyl type.
Adv. Math. \textbf{174}(1), 57--68 (2003). \url{https://doi.org/10.1016/S0001-8708(02)00051-8}


\bibitem{FKRW}
Frenkel, E., Kac, V., Radul, A., Wang, W.:
$W_{1+\infty}$ and $W(\mathfrak{gl}_N)$ with central charge $N$.
Commun. Math. Phys. \textbf{170}, 337--357 (1995).
\mbox{\url{https://doi.org/10.1007/BF02108332}}

\bibitem{KR96}
Kac, V., Radul, A.:
Representation theory of the vertex algebra $W_{1+\infty}$.
Transform. Groups \textbf{1}, 41--70 (1996).
\mbox{\url{https://doi.org/10.1007/BF02587735}}

\bibitem{FT}
Feigin, B.L., Tsygan, B.L.:
Cohomologies of Lie algebras of generalized Jacobi matrices.
Funct. Anal. Appl. \textbf{17}, 153--155 (1983).
\mbox{\url{https://doi.org/10.1007/BF01083148}}.
Russian original in Funktsional. Anal. i Prilozhen. \textbf{17}(2),
86--87 (1983).

\bibitem{FI}
Fialowski, A., Iohara, K.:
Homology of the Lie algebra $\mathfrak{gl}(\infty,R)$.
Ann. Sc. Norm. Super. Pisa Cl. Sci. (5) \textbf{22}, 835--852 (2021).
\mbox{\url{https://doi.org/10.2422/2036-2145.201902_012}}

\bibitem{FIclassical}
Fialowski, A., Iohara, K.:
Homology of Lie algebras of orthogonal and symplectic generalized
Jacobi matrices. Atti Accad. Naz. Lincei Rend. Lincei Mat. Appl.
\textbf{31}, 549--564 (2020).
\mbox{\url{https://doi.org/10.4171/RLM/904}}.
Numbering follows \href{https://arxiv.org/abs/1801.00624v4}{arXiv:1801.00624v4}.

\bibitem{Braunling}
Braunling, O.:
On the homology of Lie algebras like $\mathfrak{gl}(\infty,R)$.
Homology Homotopy Appl. \textbf{21}(2), 131--143 (2019).
\mbox{\url{https://doi.org/10.4310/HHA.2019.v21.n2.a8}}.
Numbering follows \href{https://arxiv.org/abs/1712.01822v1}{arXiv:1712.01822v1}.

\bibitem{KWY}
Kac, V.G., Wang, W., Yan, C.H.:
Quasifinite representations of classical Lie subalgebras of $W_{1+\infty}$.
Adv. Math. \textbf{139}, 56--140 (1998).
\mbox{\url{https://doi.org/10.1006/aima.1998.1753}}

\bibitem{KLib}
Kac, V.G., Liberati, J.I.:
Unitary quasi-finite representations of $W_\infty$.
Lett. Math. Phys. \textbf{53}, 11--27 (2000).
\mbox{\url{https://doi.org/10.1023/A:1026577132470}}

\bibitem{SX}
Su, Y., Xin, B.:
Classification of quasifinite $W_\infty$-modules. Israel J. Math. \textbf{151}, 223--236 (2006).
\url{https://doi.org/10.1007/BF02777363}

\bibitem{KL}
Kassel, C., Loday, J.-L.:
Extensions centrales d'alg\`ebres de Lie.
Ann. Inst. Fourier (Grenoble) \textbf{32}(4), 119--142 (1982).
\mbox{\url{https://doi.org/10.5802/aif.896}}

\end{thebibliography}
\end{document}